\documentclass[11pt]{article}

\usepackage[a4paper,margin=1.05in]{geometry}
\usepackage{amsmath,amssymb,amsthm,mathtools,bm}
\usepackage{mathrsfs}
\usepackage{booktabs}
\usepackage{enumitem}
\usepackage{microtype}
\usepackage{makecell}
\usepackage{xcolor}
\usepackage[numbers,sort&compress]{natbib}
\usepackage{fontspec}
\usepackage{graphicx,tabularx,longtable,array,needspace,placeins}

\usepackage{xurl}
\usepackage[hidelinks]{hyperref}
\graphicspath{{./}{../}}
\newcommand{\doi}[1]{\href{https://doi.org/#1}{doi:\nolinkurl{#1}}}
\hypersetup{pdftitle={Controlled DeepBSDE Training Dynamics: Revised Mathematical Draft},pdfauthor={Xinyuan Ma}}

\allowdisplaybreaks

\newtheorem{theorem}{Theorem}[section]
\newtheorem{proposition}[theorem]{Proposition}
\newtheorem{lemma}[theorem]{Lemma}
\newtheorem{corollary}[theorem]{Corollary}
\newtheorem{assumption}[theorem]{Assumption}
\newtheorem{definition}[theorem]{Definition}
\newtheorem{remark}[theorem]{Remark}

\title{The Optimal Learning-Rate for Deep BSDE Training: A Stochastic Control Framework}
\author{
    Shaolin Ji\footnotemark[1] \hspace{2em} Xinyuan Ma\footnotemark[2]
}

\date{\today}

\begin{document}

\maketitle
\footnotetext[1]{Zhongtai Securities Institute for Financial Studies, Shandong University, Jinan, Shandong 250100, PR China (jsl@sdu.edu.cn).}
\footnotetext[2]{Corresponding author. Zhongtai Securities Institute for Financial Studies, Shandong University, Jinan, Shandong 250100, PR China (202112088@mail.sdu.edu.cn).}

\begin{abstract}
DeepBSDE training depends on equation-specific learning-rate schedules. Its terminal-residual objective and backward structure make tuning these schedules through full training runs costly. We formulate the selection of a state-dependent learning-rate multiplier for localized DeepBSDE training as a finite-horizon stochastic control problem. We derive the discrete Bellman equation and characterize the continuous-time value function as a viscosity solution of the associated Hamilton–Jacobi–Bellman equation. We treat the mesh scale \(\delta\) and the noise scale \(\eta\) separately and prove that the auxiliary value functions converge as \(\delta\to0\). The diagonal limit \(\delta=\eta\to0\) yields a deterministic control problem for the localized gradient flow. Using the local structure of the HJB equation, we construct an implementable approximation to the optimal feedback. In experiments on three \(100\)-dimensional PDEs, the HJB-based method yields equation-specific gains in endpoint accuracy over the tested fixed-rate Adam baselines and reaches \(Y_0\)-error thresholds earlier on multiple equations.
\end{abstract}


\section{Introduction}
Deep neural networks are commonly trained with stochastic gradient-based algorithms, and the learning rate directly controls the scale of their parameter updates. Selecting the learning rate by grid search or repeated trials may require several full training runs, which is especially costly when each run involves simulation and numerical evaluation. This issue is acute in scientific computing, including partial differential equations (PDEs), optimal control and high-dimensional backward stochastic differential equations (BSDEs). BSDEs are closely connected to stochastic control and quasilinear parabolic PDEs. Moreover, it arises in applications such as derivative pricing~\cite{PardouxPeng1990,PardouxPeng1992,FujiiTakahashiTakahashi2019}. Traditional grid-based solvers scale poorly to tens or hundreds of dimensions. Exploiting the probabilistic connection between BSDEs and semilinear parabolic PDEs, DeepBSDE methods \cite{HanJentzenE2018,EHanJentzen2017,HanJentzenE2025} avoid a spatial grid by approximating the unknown stochastic control processes with neural networks and minimizing a terminal-condition mismatch. This mesh-free reformulation turns the numerical problem into stochastic optimization, making the computed solution directly dependent on the training dynamics.

Learning-rate selection is therefore especially consequential in DeepBSDE training. In stochastic-gradient optimization, an excessively large learning rate may cause severe oscillations or divergence, whereas an excessively small one may delay convergence~\cite{LiTaiE2019,TakaseOyamaKurihara2018}. For DeepBSDE, this issue is tied directly to the numerical formulation: stochastic states are propagated through a time-discretized recursion, and the loss is evaluated through a terminal-condition mismatch~\cite{EHanJentzen2017}. Consequently, under a fixed computational budget, slow or unstable optimization may leave large terminal residuals and affect the resulting numerical estimate. Existing implementations use fixed rates or prespecified schedules and some studies report different rates across equations. In three 100-dimensional examples, Han et al. reported Adam learning rates of $0.008$, $0.01$, and $0.0005$, spanning a factor of $20$~\cite{HanJentzenE2018}. These observations indicate that, in practical numerical implementations, the learning rate needs to be tailored to the equation being solved. In a 30-dimensional experiment, Fujii et al.~\cite{FujiiTakahashiTakahashi2019} compared several learning-rate settings. Smaller learning rates markedly delayed convergence. A learning rate of $0.1$ accelerated the initial loss reduction. However, this rate yielded a high final loss and unstable estimates of both $Y_0$ and the relative error. Taken together, these observations suggest that learning-rate choice is not merely a question of training speed: it can affect finite-budget progress, late-stage stability and the reliability of the resulting numerical estimates. This issue is especially important in derivative-pricing BSDEs, where $Y_0$ is interpreted as the initial-time price.

Various learning-rate strategies have been developed to manage the trade-off between optimization progress and training stability. Widely used learning-rate strategies include open-loop scalar policies and gradient-history-based adaptive optimizers. Fixed rates and piecewise, exponential or cosine-decay schedules remain common~\cite{HenheikEimerLindauer2025}. AdaGrad accumulates squared gradients to scale coordinate-wise updates~\cite{DuchiHazanSinger2011}. RMSProp instead emphasizes recent squared-gradient magnitudes through an exponential moving average~\cite{TielemanHinton2012}. Adam combines moving averages of the first and uncentered second moments~\cite{KingmaBa2015}. AdaGL further combines Adam-style moments and bias correction with G-L fractional derivatives to incorporate long- and short-term gradient information~\cite{ChenZhangMu2024}. Open-loop schedules prescribe the scalar learning-rate trajectory in advance, whereas adaptive optimizers rescale coordinate-wise updates using gradient history. In the cited formulations, neither approach selects a state-dependent global scalar rate by optimizing the DeepBSDE terminal-residual objective. A nominal learning rate must still be specified by the user.

Beyond open-loop schedules and gradient-history-based adaptation, objective-feedback methods adjust a global learning rate using observed optimization progress, whereas parameter-averaging schemes operate on the resulting parameter iterates. Takase et al.~\cite{TakaseOyamaKurihara2018} compare parallel training branches and select the rate producing the lowest training loss. DLRS~\cite{DharanalakotaRaikarGhosh2025} infers training states from divergence, stagnation or satisfactory progress and adjusts the rate accordingly. Dereich, Jentzen and Riekert~\cite{DereichJentzenRiekert2026} evaluate a geometric grid of candidate rates using independently sampled evaluation data. Their numerical experiment reports that candidate screening can improve over the tested constant learning rate on the evaluated PDE-learning tasks. Their mean-square convergence result, however, concerns a simplified adaptive SGD scheme for convex quadratic objectives. Moreover, parallel branches and candidate-grid evaluation require additional training or objective-evaluation work. Averaged Adam and PADAM form a related but distinct line of research. They use parameter averaging and report improved error metrics on scientific machine-learning tasks, including DeepBSDE~\cite{DereichJentzenRiekert2025,JentzenKranzRiekert2025}. Their defining mechanism acts on the generated parameter iterates rather than selecting the learning rate for the current training state.

In parallel, learning-rate adaptation has been formulated as a sequential-decision or meta-optimization problem, allowing online decisions to incorporate richer training states or longer-horizon objectives. Reinforcement-learning schedulers can use richer training-state descriptions than a scalar loss. In the fault-classification experiments of Wen et al.~\cite{WenLiGao2021}, this approach was accompanied by substantially higher total training time. Guo and Mounjid~\cite{GuoMounjid2024} derive LADAM from a stochastic-control model for GAN training. Hypergradient descent updates the learning rate using a derivative of the objective with respect to that rate~\cite{ChuGaoYeUdell2025}. Sharifnassab et al.~\cite{SharifnassabSalehkaleybarSutton2025} propose MetaOptimize, an online framework that adapts step sizes and other meta-parameters by estimating how current choices affect discounted future losses. These formulations provide several ways to make learning-rate decisions online. However, none of the cited formulations simultaneously takes the DeepBSDE terminal-residual objective as a terminal cost and analyzes the discrete-to-continuous relation between the associated control values. 

Since learning-rate controllers can behave differently across models and tasks~\cite{HenheikEimerLindauer2025}, we focus on a formulation tailored to the DeepBSDE terminal-residual objective. Modified-equation analysis shows that the learning rate enters both the descent drift and the diffusion approximation of stochastic-gradient noise~\cite{LiTaiE2019}. We therefore formulate DeepBSDE learning-rate selection as a finite-horizon stochastic control problem. The BSDE time discretization and neural-network architecture are held fixed. The population terminal-residual loss is the terminal cost. We ensure nonanticipativity by selecting a positive scalar control before sampling an independent update mini-batch. Localization preserves the terminal objective and yields globally bounded and Lipschitz coefficients. Our pathwise polynomial bounds for the discretized BSDE and its parameter derivatives justify differentiation under expectation and establish polynomial growth of the loss, regularity of the dynamics and the existence of optimal Borel Markov selectors. Guo and Mounjid~\cite{GuoMounjid2024} develop a stochastic-control formulation and viscosity characterization for GAN training. For DeepBSDE, we construct a tailored continuous-time surrogate. The weak dynamic programming principle of Bouchard and Touzi~\cite{BouchardTouzi2011} yields a viscosity HJB characterization whose second-order term contains the mini-batch gradient covariance.

Inspired by the weak-convergence framework of~\cite{LiTanTang2024}, we introduce an auxiliary discrete model that separates the update mesh from the stochastic-noise scale. We establish tightness on canonical path space and identify limit points through the martingale problem. Lipschitz step feedbacks approximate strict discrete step controls and yield the complementary value bound. Together, these arguments establish convergence to the continuous-time control value. Along the SGD diagonal, the discrete values converge to the zero-noise control value. For a fixed positive noise parameter, they converge to the positive-noise control value. These results establish both scaling limits for the localized DeepBSDE training dynamics.

We conduct a paired empirical evaluation of the complete HJB-induced optimization scheme against three fixed-rate Adam configurations on three 100-dimensional PDE benchmarks, using ten matched seeds for each method-equation combination and $120$ runs in total. The controller achieves a lower mean endpoint validation loss on HJB-LQ, a lower mean absolute endpoint $Y_0$ error on Black-Scholes with default risk and lower means for both endpoint metrics on Allen-Cahn. It also records an earlier first observed hit of the run-specific $Y_0$-error threshold on HJB-LQ and Black-Scholes with default risk. Overall, these results demonstrate benchmark-specific improvements in DeepBSDE solution quality across all three equations and provide a paired characterization of threshold attainment and computational cost.

Section~2 reviews the DeepBSDE formulation and develops the fixed-grid gradient estimates and localization. Section~3 formulates the discrete and continuous control problems and their dynamic programming equations. Section~4 establishes value convergence and identifies the relevant noise limits. Section~5 presents the HJB-induced controller and the paired experiments on the three 100-dimensional benchmarks.

\section{DeepBSDE Formulation and Stochastic Gradient Structure}
\subsection{Neural Network}
We now define the notation and basic concepts for feedforward neural networks used later. Let 
\[\mathcal{LL}_{d_1,d_2}^{\rho} = \left\{ \psi : \mathbb{R}^{d_1} \to \mathbb{R}^{d_2} \;\middle|\; \exists (\mathcal{W}, \beta) \in \mathbb{R}^{d_2 \times d_1} \times \mathbb{R}^{d_2},\; \psi(x) = \rho(\mathcal{W}x + \beta) \right\}\]
represent the set of layer functions with input dimension \(d_1\), output dimension \(d_2\), and nonlinear activation function \(\rho : \mathbb{R}^{d_2} \to \mathbb{R}^{d_2}\). The activation function \(\rho\) works componentwise using a one-dimensional activation function, namely
\[\rho(x_1, x_2, \dots, x_{d_2}) = \bigl(\overline{\rho}(x_1), \overline{\rho}(x_2), \dots, \overline{\rho}(x_{d_2})\bigr),\]
with \(\overline{\rho} : \mathbb{R} \to \mathbb{R}\), applied to the affine map \(x \in \mathbb{R}^{d_1} \mapsto \mathcal{W}x + \beta \in \mathbb{R}^{d_2}\), where \(\mathcal{W} \in \mathbb{R}^{d_2 \times d_1}\) is the weight and \(\beta \in \mathbb{R}^{d_2}\) is the bias. We write \(\mathcal{LL}_{d_1,d_2}^{\rho}\) as \(\mathcal{LL}_{d_1,d_2}\) when \(\rho\) denotes the identity function. The set of feedforward neural networks is defined as
\begin{equation*}
    \begin{split}
\mathcal{NN}_{\mathbf{d}_0,\mathbf{d}}^{\rho,L,\mathbf{n}}=& \{ \varphi : \mathbb{R}^{\mathbf{d}_0} \to \mathbb{R}^{\mathbf{d}} \;|\; \exists \psi_0 \in \mathcal{LL}_{\mathbf{d}_0,n_0}^{\rho_0},\; \exists \psi_\ell \in \mathcal{LL}_{n_{\ell-1},n_\ell}^{\rho_\ell},\; \ell = 1,2,\dots,L-1,\;\\
        &\exists \psi_L \in \mathcal{LL}_{n_{L-1},\mathbf{d}},\; \varphi = \psi_L \circ \psi_{L-1} \circ \cdots \circ \psi_0 \}
    \end{split}
\end{equation*}
with input dimension \(\mathbf{d}_0\), output dimension \(\mathbf{d}\), and \(L\) hidden layers with \(n_\ell\) neurons in the \(\ell\)-th layer for \(\ell = 0,1,\dots,L-1\). Naturally, the coefficients \(\mathbf{d}_0, \mathbf{d}, L, \mathbf{n} = {n_\ell}_{0 \le \ell \le L-1}\) and the activation functions \(\rho = \{\rho_\ell\}_{0 \le \ell \le L-1}\) form the architecture of the network.

\subsection{A time-discretization algorithm}
Let \(d\) and \(q\) be positive integers denoting the dimensions of the forward state and the driving Brownian motion, respectively. Fix a physical terminal time \(T > 0\) and positive integers \(N\) and \(M\), where \(N\) is the number of physical time steps and \(M\) is the mini-batch size. Let
\[0 = s_0 < s_1 < \cdots < s_N = T, \qquad \Delta s_i = s_{i+1} - s_i,\]
be a fixed physical time grid.

Let \(W = (W_s)_{0 \le s \le T}\) be a standard \(q\)-dimensional Brownian motion on a probability space \((\Omega, \mathcal{F}, \mathbb{P})\), and let \(\mathbb{E}\) denote expectation with respect to \(\mathbb{P}\). Define the Brownian increments by
\[
\Delta W_i := W_{s_{i+1}} - W_{s_i}, \qquad i = 0, \dots, N - 1.
\]
These increments are independent and satisfy \(\Delta W_i \sim \mathcal{N}(0, \Delta s_i I_q)\), where \(I_q\) denotes the \(q \times q\) identity matrix. For \(m = 1, \dots, M\), let \(W^m\) be independent copies of \(W\) and set \(\Delta W_i^m := W_{s_{i+1}}^m - W_{s_i}^m\).

Let \(b : [0, T] \times \mathbb{R}^d \to \mathbb{R}^d\) and \(\sigma : [0, T] \times \mathbb{R}^d \to \mathbb{R}^{d \times q}\) be the Borel measurable drift and diffusion coefficients of the forward equation. The continuous forwar-backward equations motivating the discretization are 
\begin{align}
 dX_t &= b(t,X_t)\,dt+\sigma(t,X_t)\,dW_t, \qquad X_0=x_0,\label{eq:fwd}\\
 -dY_t &= f(t,X_t,Y_t,Z_t)\,dt-Z_t^\top dW_t,\qquad Y_{T}=\Phi(X_{T}).\label{eq:bsde}
\end{align}
Fix a deterministic initial state \(x_0 \in \mathbb{R}^d\). The forward process is simulated by
\begin{equation}
X_{i+1}^m = X_i^m + b(s_i, X_i^m) \Delta s_i + \sigma(s_i, X_i^m) \Delta W_i^m, \qquad X_0^m = x_0,
\end{equation}
for \(i = 0, \dots, N - 1\) and \(m = 1, \dots, M\). Here, \(X_i^m \in \mathbb{R}^d\) denotes the simulated forward state at time \(s_i\) along the \(m-\)th sample path. 

Using the feedforward network class defined above, let \(y_0 \in \mathbb{R}\) be a trainable parameter approximating its initial value. Fix an architecture \((\rho, L_z, \mathbf{n})\) and choose a network \(z_{\theta_z} \in \mathcal{N}\mathcal{N}_{1+d, q}^{\rho, L_z, \mathbf{n}}\). Here, \(L_z\) is the number of hidden layers, and \(\theta_z \in \mathbb{R}^{d_z}\) collects all \(d_z\) weights and biases. We set
\begin{equation}
Z_i^{\theta, m} = z_{\theta_z}(s_i, X_i^m), \qquad i = 0, \dots, N - 1, \quad m = 1, \dots, M.
\end{equation}
The same network parameters are used at every physical time step. The full trainable parameter vector is \(\theta = (y_0, \theta_z) \in \mathbb{R}^{d_\theta}\), where \(d_\theta := 1 + d_z\).

Let \(f : [0, T] \times \mathbb{R}^d \times \mathbb{R} \times \mathbb{R}^q \to \mathbb{R}\) be the Borel measurable BSDE generator, and let \(\Phi : \mathbb{R}^d \to \mathbb{R}\) be the Borel measurable terminal function. For each sample path, define the scalar process \(Y_i^{\theta, m}\) recursively by
\begin{align}
\label{disBSDE}
Y_0^{\theta, m} &= y_0, \notag \\
Y_{i+1}^{\theta, m} &= Y_i^{\theta, m} - f(s_i, X_i^m, Y_i^{\theta, m}, Z_i^{\theta, m}) \Delta s_i + (Z_i^{\theta, m})^\top \Delta W_i^m,
\end{align}
for \(i = 0, \dots, N - 1\). In particular,
\begin{equation}
Y_N^{\theta, m} = y_0 - \sum_{i=0}^{N-1} f(s_i, X_i^m, Y_i^{\theta, m}, Z_i^{\theta, m}) \Delta s_i + \sum_{i=0}^{N-1} (Z_i^{\theta, m})^\top \Delta W_i^m.
\end{equation}
The terminal target along the \(m-\)th sample path is \(\Phi(X_N^m)\). 

Throughout the paper, let \(\zeta := (\Delta W_0, \dots, \Delta W_{N-1}) \in (\mathbb{R}^q)^N\) denote the random input for one simulated path on the fixed physical time grid. Since \(X_0 = x_0\) is deterministic, the recursions above determine \(X_i(\zeta)\) and \(Y_i^\theta(\zeta)\) from \(\zeta\) and \(\theta\). Define the single-path loss and the population loss by 
\begin{equation}
\ell(\theta; \zeta) = \left| Y_N^\theta(\zeta) - \Phi(X_N(\zeta)) \right|^2, \qquad L(\theta) = \mathbb{E}[\ell(\theta; \zeta)].
\end{equation}
For each fixed \(\theta\), the single-path loss \(\ell(\theta; \zeta)\) is a random variable, whereas \(L(\theta)\) is its deterministic expectation over the path sampling. The regularity and moment assumptions below ensure that these quantities and the following gradients are well defined. The single-path gradient and its mean are
\begin{equation}
g(\theta; \zeta) = \nabla_\theta \ell(\theta; \zeta), \qquad \bar{g}(\theta) = \mathbb{E}[g(\theta; \zeta)].
\end{equation}
Here, \(\nabla_\theta\) denotes the gradient with respect to the full parameter vector \(\theta\), so that \(g(\theta; \zeta)\) and \(\bar{g}(\theta)\) belong to \(\mathbb{R}^{d_\theta}\).

Fix a mini-batch size $M\geq 1$. At each training iteration $k=0,1,2,\ldots$, let  \((\zeta_k^{1}, \dots, \zeta_k^{M})\) be a mini-batch of independent copies of \(\zeta\). The mini-batches are independent across training iterations and are sampled independently of the preceding training history. Define the mini-batch loss as the random function
\begin{equation}
L^k(\theta) := \frac{1}{M} \sum_{m=1}^M \ell(\theta; \zeta_k^{m}).
\end{equation}
Starting from a fixed parameter vector \(\theta_0 \in \mathbb{R}^{d_\theta}\), stochastic gradient descent with learning rate \(\eta > 0\) is given by
\begin{equation}
\theta_{k+1} = \theta_k - \eta \left. \nabla_\theta L^k(\theta) \right|_{\theta=\theta_k} = \theta_k - \frac{\eta}{M} \sum_{m=1}^M g(\theta_k; \zeta_k^{m}).
\end{equation}
The index \(k\) counts training iterations and is distinct from the physical time index \(i\).

Throughout this paper, \(\|\cdot\|\) denotes the Euclidean norm for vectors and the Euclidean norm of all entries for matrices and higher-order tensors. \(\|\cdot\|_{L^{\infty}}\) denotes the $L^{\infty}$-norm. For a scalar, it denotes the absolute value. The notation \(D_\theta^j\) denotes the derivative of order \(j\) with respect to \(\theta\), with \(D_\theta^0\) interpreted as the function itself. The notation \(D_{(y,z)}^j\) is interpreted analogously. 

\begin{assumption}
\label{assumptionBSDE}
The physical time grid $0=s_0<\cdots<s_N=T_{\mathrm{PDE}}$ and the network architecture are fixed. The following conditions hold.
\begin{enumerate}
    \item[(i)] For each hidden layer \(\ell = 0, \dots, L_z - 1\), the scalar activation \(\bar{\rho}_\ell : \mathbb{R} \to \mathbb{R}\) underlying \(\rho_\ell\) belongs to \(C^2(\mathbb{R})\), and \(\bar{\rho}_\ell, \bar{\rho}'_\ell, \bar{\rho}''_\ell\) have at most polynomial growth. 
    \item[(ii)] The generator $f:[0,T]\times \mathbb{R}^d\times\mathbb{R}\times \mathbb{R}^q\to\mathbb{R}$ is jointly Borel measurable. For every \((s, x) \in [0, T] \times \mathbb{R}^d\), the mapping \((y, z) \mapsto f(s, x, y, z)\) belongs to \(C^2(\mathbb{R} \times \mathbb{R}^q)\). Moreover, there exist deterministic constants \(C > 0\) and \(r \ge 1\) such that
\begin{equation}
\label{fassumption}
    \sum_{j=0}^2 \left\| D_{(y,z)}^j f(s, x, y, z) \right\| \le C(1 + \|x\|^r + |y|^r + \|z\|^r)
\end{equation}
for all \((s, x, y, z) \in [0, T] \times \mathbb{R}^d \times \mathbb{R} \times \mathbb{R}^q\). The constants \(C\) and \(r\) are independent of \(s, x, y, z\). Choosing \(r\ge1\) is without loss of generality: any nonnegative polynomial-growth exponent can be replaced by its maximum with one, after increasing \(C\).
    \item[(iii)] For a single-path Euler scheme \((X_i)_{i=0}^N\) with \(X_0 = x_0\), and for every \(p \in [1,\infty)\)
\[\mathbb{E} \left[ \max_{0 \le i \le N} \|X_i\|^p + |\Phi(X_N)|^p \right] < \infty.\]
\end{enumerate}
\end{assumption}
\begin{remark}[Growth of the network and its parameter derivatives]
For related observations on the input regularity of network realizations under smooth periodic activations, see \cite[Section~2.4, p.~4069]{CarmonaLauriere2022}. For every compact parameter set \(K\subset\mathbb R^{d_\theta}\), there exist deterministic constants \(C_K>0\) and \(r_K\geq0\) such that
\begin{equation}
    \label{Zestimate}
    \sup_{\theta\in K}\max_{0\leq i<N}\sum_{j=0}^{2}
    \left\|D_\theta^j z_{\theta_z}(s_i,x)\right\| \leq C_K\bigl(1+\|x\|^{r_K}\bigr),
    \qquad x\in\mathbb R^d.
\end{equation}
Here, \(D_\theta^0 z_{\theta_z}:=z_{\theta_z}\), and the norms are the Euclidean norm for \(j=0\) and the corresponding operator norms
for \(j=1,2\). The constants may depend on \(K\), the fixed architecture, the activation functions and the time grid.
\end{remark}
The preceding assumptions concern the loss of fixed-architecture problem. All constants in the following estimates may depend on the fixed physical grid and architecture.

\subsection{Pathwise derivatives and stochastic gradients}

For $\theta=(y_0,\theta_z)$, set
\[
Z_i^\theta:=z_{\theta_z}(s_i,X_i),
\qquad i=0,\ldots,N-1,
\]
and let $(Y_i^\theta)_{i=0}^N$ denote the backward recursion \eqref{disBSDE}, initialized by $Y_0^\theta=y_0$.

Gradients of scalar-valued functions are taken as column vectors, and $D_\theta Z_i^\theta\in\mathbb R^{q\times d_\theta}$ denotes the Jacobian of $Z_i^\theta$ with respect to $\theta$. For $i=0,\ldots,N-1$, define
\[
f_{y,i}^\theta
:=
D_yf(s_i,X_i,Y_i^\theta,Z_i^\theta),
\qquad
f_{z,i}^\theta
:=
D_zf(s_i,X_i,Y_i^\theta,Z_i^\theta)
\in\mathbb R^q.
\]
Let $e_1=(1,0,\ldots,0)^\top\in\mathbb R^{d_\theta}$ be the coordinate vector corresponding to $y_0$.

\begin{lemma}
\label{BSDElemma}
Suppose Assumption~\ref{assumptionBSDE} holds. Then $\theta\mapsto Y_i^\theta$ is twice continuously differentiable almost surely for every $i=0,\ldots,N$. Its first derivative satisfies $D_\theta Y_0^\theta=e_1$ and
\begin{equation}
\label{BSDE_deriv}
D_\theta Y_{i+1}^\theta
=
(1-f_{y,i}^\theta\Delta s_i)D_\theta Y_i^\theta
+
(D_\theta Z_i^\theta)^\top
(\Delta W_i-f_{z,i}^\theta\Delta s_i),
\qquad i=0,\ldots,N-1.
\end{equation}
The single-path loss gradient is $g(\theta;\zeta)=2(Y_N^\theta-\Phi(X_N))D_\theta Y_N^\theta.$ Moreover, for every compact set
$K\subset\mathbb R^{d_\theta}$ and every finite $p\geq1$,
\begin{equation}
\label{estimateBSDE}
\mathbb E\!\left[\sup_{\theta\in K}\left(
\|D_\theta Y_N^\theta\|^p+\|g(\theta;\zeta)\|^p
+\|D_\theta g(\theta;\zeta)\|^p\right)\right]<\infty.
\end{equation}
Consequently,
\[L\in C_{\mathrm{loc}}^2(\mathbb R^{d_\theta};\mathbb R),\qquad\bar g=D_\theta L\in C_{\mathrm{loc}}^1(\mathbb R^{d_\theta};\mathbb R^{d_\theta}).\]
\end{lemma}

\begin{proof}
The forward states do not depend on $\theta$. The finite backward recursion and the $C^2$ assumptions therefore imply pathwise $C^2$ regularity by the chain rule. Differentiating \eqref{disBSDE} gives \eqref{BSDE_deriv} and the stated formula for $g$.

For the second derivative, define
\[
J_i^\theta
:=
\begin{pmatrix}
(D_\theta Y_i^\theta)^\top\\
D_\theta Z_i^\theta
\end{pmatrix}
\in\mathbb R^{(q+1)\times d_\theta}.
\]
For $j=1,\ldots,q$, write $\Delta W_{i,j}$, $f_{z,i,j}^\theta$ and $Z_{i,j}^\theta$ for the $j-$th coordinates of $\Delta W_i$, $f_{z,i}^\theta$ and $Z_i^\theta$, respectively. Differentiating once more gives $D_\theta^2Y_0^\theta=0$ and
\begin{equation}
\label{14}
\begin{split}
D_\theta^2Y_{i+1}^\theta={}&
(1-f_{y,i}^\theta\Delta s_i)D_\theta^2Y_i^\theta+\sum_{j=1}^q(\Delta W_{i,j}-f_{z,i,j}^\theta\Delta s_i)D_\theta^2Z_{i,j}^\theta\\
&-\Delta s_i(J_i^\theta)^\top D_{(y,z)}^2f(s_i,X_i,Y_i^\theta,Z_i^\theta)J_i^\theta.
\end{split}
\end{equation}
We next derive a pathwise bound uniform over compact parameter sets. Define
\begin{equation}
\label{stochastic_part}
\mathcal R(\zeta):=1+\max_{0\leq i\leq N}|X_i|+\sum_{i=0}^{N-1}|\Delta W_i|+|\Phi(X_N)|.
\end{equation}
Assumption~\ref{assumptionBSDE}(iii) and Gaussian moments imply $\mathbb E[\mathcal R^p]<\infty$ for every finite $p\geq1$. Fix a compact set $K\subset\mathbb R^{d_\theta}$. By \eqref{Zestimate}, there exist deterministic constants $C_K<\infty$ and $b_K\geq0$ such that
\[\sup_{\theta\in K}\max_{0\leq i<N}\sum_{j=0}^2|D_\theta^jZ_i^\theta|
\leq C_K\mathcal R^{b_K}.\]
The initial value $Y_0^\theta$ and its first- and second-order parameter derivatives are uniformly bounded on $K$. By the polynomial bounds on $f$ and its derivatives, the recursions \eqref{disBSDE}, \eqref{BSDE_deriv} and \eqref{14} propagate polynomial bounds in $\mathcal R$ from index $i$ to index $i+1$, uniformly over $\theta\in K$. Since there are finitely many steps, induction yields deterministic constants $C_K<\infty$ and $a_K\geq0$ such that
\begin{equation}
\label{eq:pathwise-parameter-envelope}
\sup_{\theta\in K}
\max_{0\leq i\leq N}
\sum_{j=0}^2|D_\theta^jY_i^\theta|
\leq C_K\mathcal R^{a_K}\qquad\text{almost surely}.
\end{equation}
The suprema are measurable because the sample functions are continuous in $\theta$, so each supremum over $K$
equals the supremum over a countable dense subset.

Differentiating the formula for $g$ gives
\[
D_\theta g(\theta;\zeta)
=
2D_\theta Y_N^\theta(D_\theta Y_N^\theta)^\top
+
2(Y_N^\theta-\Phi(X_N))D_\theta^2Y_N^\theta.
\]
Thus $\ell$, $g$ and $D_\theta g$ also admit polynomial bounds in $\mathcal R$, uniformly over $K$. Taking arbitrary finite powers and expectations proves \eqref{estimateBSDE} and, in particular,
\begin{equation}
\label{16}
\mathbb E\!\left[
\sup_{\theta\in K}
\bigl(
\ell(\theta;\zeta)
+|g(\theta;\zeta)|
+|D_\theta g(\theta;\zeta)|
\bigr)
\right]
<\infty.
\end{equation}
Dominated differentiation and dominated convergence on compact neighborhoods therefore yield
\[
D_\theta L(\theta)
=
\mathbb E[g(\theta;\zeta)]
=
\bar g(\theta),
\qquad
D_\theta^2L(\theta)
=
\mathbb E[D_\theta g(\theta;\zeta)],
\]
together with continuity of these derivatives. This proves the asserted regularity.
\end{proof}
The moment estimate allows us to define the gradient noise covariance matrix
\begin{equation}
\Sigma(\theta) = \mathbb{E}\left[ (g(\theta; \zeta) - \bar{g}(\theta))(g(\theta; \zeta) - \bar{g}(\theta))^\top \right] \in \mathbb{R}^{d_\theta \times d_\theta}, 
\end{equation}
where expectation is taken over the path input \(\zeta\). This matrix is finite, symmetric and positive semidefinite. For \(M\) independent copies \(\zeta^{(1)}, \dots, \zeta^{(M)}\) of \(\zeta\), write \(\zeta^M := (\zeta^{(1)}, \dots, \zeta^{(M)})\) and define the mini-batch gradient
\begin{equation}
G(\theta; \zeta^M) = \frac{1}{M} \sum_{m=1}^M g(\theta; \zeta^{(m)}). 
\end{equation}
Since $\zeta^{(1)},\ldots,\zeta^{(M)}$ are mutually independent and have the same distribution as $\zeta$. For every $\theta\in\mathbb{R}^{d_{\theta}}$, we have 
\[\mathbb E[G(\theta;\zeta^M)]=\bar g(\theta),\quad \operatorname{Cov}\bigl(G(\theta;\zeta^M)\bigr)=\frac{1}{M}\Sigma(\theta)\]

\subsection{Localization}
The preceding estimates provide moment bounds and regularity on compact parameter sets, but do not establish global Lipschitz continuity of the original coefficients. Localization constructs a globally well-posed auxiliary model while preserving the original updates within a prescribed parameter region. We therefore use the standard coefficient-localization technique from stochastic differential equation theory; see \cite[Section~5.6, proof of Theorem~5.6.2]{VanHandel2007}. The following analysis assumes that the parameters lie in a compact set.

Fix $R>0$ and an integer $M\geq1$. Let $B_R:=\{\theta\in\mathbb R^{d_\theta}:\|\theta\|<R\}$ and denote its closure and complement by
$\overline B_R$ and $B_R^c:=\mathbb R^{d_\theta}\setminus B_R$. Choose $\chi_R\in C_c^\infty(\mathbb R^{d_\theta};[0,1])$ such that
\[\chi_R=1\quad\text{on }\overline B_R,\qquad\chi_R=0\quad\text{on }B_{R+1}^c.\]
Define the localized quantities by
\begin{equation}
G_R(\theta;\zeta^M)
:=\chi_R(\theta)G(\theta;\zeta^M),\quad\bar g_R(\theta):=\chi_R(\theta)\bar g(\theta),\quad
\Sigma_R(\theta):=\chi_R(\theta)^2\Sigma(\theta).
\end{equation}
Since $\chi_R(\theta)$ is deterministic for each fixed $\theta$, we have
\begin{equation}
\label{localidentity}
\mathbb E[G_R(\theta;\zeta^M)]
=
\bar g_R(\theta),
\qquad
\operatorname{Cov}(G_R(\theta;\zeta^M))
=
\frac1M\Sigma_R(\theta),
\qquad \theta\in\mathbb R^{d_\theta}.
\end{equation}
The cutoff acts on the stochastic gradient used in the parameter update and leaves the original loss
$L(\theta)=\mathbb E\!\left[|Y_N^\theta-\Phi(X_N)|^2\right]$ unchanged. Thus, $L$ remains the terminal cost for the auxiliary localized training dynamics.

\begin{remark}
Since $\bar g=\nabla L$, the localized mean update direction is $\bar g_R=\chi_R\nabla L$. This differs from multiplying the loss by the cutoff, since $\nabla(\chi_R L)=\chi_R\nabla L+L\nabla\chi_R.$ The preceding moment estimates imply that $L$ is bounded on every compact parameter set. Indeed, for every compact $K\subset\mathbb R^{d_\theta}$,
\[
0\leq\sup_{\theta\in K}L(\theta)
\leq
2\sup_{\theta\in K}\mathbb E|Y_N^\theta|^2
+
2\mathbb E|\Phi(X_N)|^2
<\infty.
\]
This bound concerns the original loss on compact sets; localization alone does not make $L$ globally bounded.
\end{remark}

\begin{remark}
A closely related localization strategy is discussed in \cite[Remark~11]{LiTaiE2019}, where the required global regularity may be obtained by modifying the loss outside a region containing the SGD iterates. In our construction, we instead apply the cutoff directly to the stochastic gradient. The localized and original updates agree whenever the current state lies in $B_R$. We formulate the value-function analysis below for a fixed localization radius; passing to the unlocalized dynamics is a separate limiting step that requires uniform exit-probability and terminal-cost integrability estimates.
\end{remark}

The following lemma establishes joint measurability and pathwise continuity of the localized mini-batch gradient, together with uniform moment bounds and a mean-square Lipschitz estimate for its centered noise.

\begin{lemma}
The mapping $(\theta,\zeta^M)\mapsto G_R(\theta;\zeta^M)$ is jointly measurable, and $\theta\mapsto G_R(\theta;\zeta^M)$ is continuous for almost every $\zeta^M$. Define the centered noise by
\begin{equation}
\label{centered-noise}
    \xi_R(\theta;\zeta^M):=G_R(\theta;\zeta^M)-\bar g_R(\theta).
\end{equation}
For every finite $p\geq1$, there exists a finite constant $C_{R,M,p}$, independent of $\theta$, such that $\sup_{\theta\in\mathbb R^{d_\theta}}\mathbb E\!\left[|\xi_R(\theta;\zeta^M)|^p\right]\leq C_{R,M,p}.$ Moreover, there exists a finite constant $C_{R,M}$, independent of $\theta_1$ and $\theta_2$, such that
\[
\mathbb E\!\left[
|\xi_R(\theta_1;\zeta^M)-\xi_R(\theta_2;\zeta^M)|^2
\right]
\leq
C_{R,M}|\theta_1-\theta_2|^2,
\qquad
\theta_1,\theta_2\in\mathbb R^{d_\theta}.
\]
\end{lemma}

\begin{proof}
Joint measurability and pathwise continuity follow from the corresponding properties of $G$ and the smoothness of $\chi_R$. By the preceding moment estimates, the cutoff properties, and Jensen's inequality for every $\theta\in\mathbb R^{d_\theta}$ and $p\geq2$,
\[\begin{aligned}
\mathbb E\!\left[|\xi_R(\theta;\zeta^M)|^p\right]
&=\mathbb E\!\left[|G_R(\theta;\zeta^M)-\bar g_R(\theta)|^p\right]\\
&\leq2^{p-1}\left(\mathbb E|G_R(\theta;\zeta^M)|^p+|\bar g_R(\theta)|^p\right)\\
&\leq2^p\mathbb E|G_R(\theta;\zeta^M)|^p\leq C_{R,M,p}.
\end{aligned}\]
Taking the supremum over $\theta$ proves the moment estimate for $p\geq2$. The remaining exponents follow from the second-moment bound. To establish the mean-square Lipschitz estimate, define
\[
\Lambda_R(\zeta^M)
:=
\sup_{\theta\in\overline B_{R+1}}
\left(
\|D_\theta G(\theta;\zeta^M)\|
+
\|\nabla\chi_R\|_\infty
|G(\theta;\zeta^M)|
\right).
\]
The product rule and the cutoff properties show that $\Lambda_R(\zeta^M)$ bounds the derivative of $G_R(\cdot;\zeta^M)$ globally. The mean value theorem therefore gives a pathwise global Lipschitz bound with constant $\Lambda_R(\zeta^M)$. The preceding moment estimates also imply $\mathbb E[\Lambda_R^2]<\infty$.

Fix $\theta_1,\theta_2\in\mathbb R^{d_\theta}$. By the definition of the centered noise,
\[\begin{aligned}
\xi_R(\theta_1;\zeta^M)-\xi_R(\theta_2;\zeta^M)={}&
G_R(\theta_1;\zeta^M)-G_R(\theta_2;\zeta^M)\\&-
\mathbb E\!\left[G_R(\theta_1;\zeta^M)-G_R(\theta_2;\zeta^M)\right].
\end{aligned}\]
Hence the variance identity and the pathwise Lipschitz bound yield
\[
\begin{aligned}
&\mathbb E\!\left[
|\xi_R(\theta_1;\zeta^M)-\xi_R(\theta_2;\zeta^M)|^2
\right]\\
&\quad=
\mathbb E\!\left[
|G_R(\theta_1;\zeta^M)-G_R(\theta_2;\zeta^M)|^2
\right]
-
\left|
\mathbb E\!\left[
G_R(\theta_1;\zeta^M)-G_R(\theta_2;\zeta^M)
\right]
\right|^2\\
&\quad\leq
\mathbb E\!\left[
|G_R(\theta_1;\zeta^M)-G_R(\theta_2;\zeta^M)|^2
\right]\\
&\quad\leq
\mathbb E[\Lambda_R^2]|\theta_1-\theta_2|^2.
\end{aligned}
\]
Taking $C_{R,M}:=\mathbb E[\Lambda_R^2]$ completes the proof.
\end{proof}
\begin{lemma}[Polynomial growth and uniform integrability]
\label{lem:loss-growth-ui}
Suppose Assumption~\ref{assumptionBSDE} holds. Then there exist constants $C<\infty$ and $p\geq1$ such that
\[
|z_{\theta_z}(s_i,x)|
\leq C(1+|\theta|)^p(1+|x|)^p,
\qquad
\theta\in\mathbb R^{d_\theta},\quad
x\in\mathbb R^d,\quad i=0,\ldots,N-1.
\]
Let $r\geq1$ be the growth exponent of $f$ in that assumption and set $\widetilde r:=2(p+1)r^N$. After increasing $C$, we have
\begin{equation}
\label{eq:loss-polynomial-growth}
0\leq L(\theta)\leq C(1+|\theta|^{\widetilde r}),
\qquad \theta\in\mathbb R^{d_\theta}.
\end{equation}
Let $U$ be a compact control set, for every fixed $R>0$, $M\in\mathbb N$ and $\eta_0>0$,
\begin{equation}
\label{eq:one-step-cost-second-moment}
\sup_{0<\eta\leq\eta_0}
\sup_{\theta\in\overline B_{R+1}}
\sup_{u\in U}
\mathbb E\!\left[
L\bigl(\theta-\eta uG_R(\theta;\zeta^M)\bigr)^2
\right]<\infty.
\end{equation}
Hence the corresponding family of one-step terminal costs is uniformly integrable.
\end{lemma}

\begin{proof}
The network estimate follows by composing the affine layers and polynomial-growth activations. Fix $\theta$ and write
\[
A:=(1+|\theta|)\mathcal R,\qquad a_i:=(p+1)r^i.
\]
By \eqref{stochastic_part}, $A\geq1$ and $|Z_i^\theta|\leq CA^p$. The growth bound on $f$ and the recursion \eqref{disBSDE} give
\[
|Y_{i+1}^\theta|
\leq C\bigl(1+|Y_i^\theta|^r+A^{pr}+A^{p+1}\bigr).
\]
Since $|Y_0^\theta|\leq A^{a_0}$ and $a_{i+1}=ra_i\geq\max\{pr,p+1\}$, induction yields $|Y_i^\theta|\leq CA^{a_i}$ for $i=0,\ldots,N$. As $|\Phi(X_N)|\leq\mathcal R$ and $2a_N=\widetilde r$, we obtain
\[
L(\theta)
=\mathbb E\bigl[|Y_N^\theta-\Phi(X_N)|^2\bigr]
\leq C(1+|\theta|)^{\widetilde r}\,
       \mathbb E[\mathcal R^{\widetilde r}]
\leq C(1+|\theta|^{\widetilde r}),
\]
which proves \eqref{eq:loss-polynomial-growth}.

By Jensen's inequality and \eqref{estimateBSDE},
\[
\sup_x \mathbb E\bigl[|G_R(x;\zeta^M)|^{2\widetilde r}\bigr]
\leq \mathbb E\Bigl[
  \sup_{x\in\overline B_{R+1}}|g(x;\zeta)|^{2\widetilde r}
\Bigr]<\infty.
\]
For $|\theta|\leq R+1$, $u\in U$, and $0<\eta\leq\eta_0$, the growth estimate therefore gives
\[
\mathbb E\bigl[L(\theta-\eta uG_R(\theta;\zeta^M))^2\bigr]
\leq C\Bigl(1+\sup_x
\mathbb E\bigl[|G_R(x;\zeta^M)|^{2\widetilde r}\bigr]\Bigr),
\]
with $C$ independent of $\theta$, $u$, and $\eta$. This proves \eqref{eq:one-step-cost-second-moment} and hence uniform integrability.
\end{proof}

We next establish global Lipschitz continuity of the square root of the localized mini-batch gradient covariance. The following lemma derives this property from the mean-square Lipschitz estimate for the centered noise, without requiring the covariance matrix to be nondegenerate.

\begin{lemma}
\label{squarerootdiffusion}
Fix $R>0$ and $M\in\mathbb N$, and set
\[
A_R(\theta)
:=\mathbb E\!\left[
\xi_R(\theta;\zeta^M)\xi_R(\theta;\zeta^M)^\top
\right]
=\frac{\Sigma_R(\theta)}{M}
=\frac{\chi_R(\theta)^2}{M}\Sigma(\theta),
\qquad
\sigma_g(\theta):=A_R(\theta)^{1/2},
\]
where $A_R(\theta)^{1/2}$ denotes the principal square root. If the preceding mean-square Lipschitz estimate holds with constant $C_{R,M}$, then
\[\|\sigma_g(\theta_1)-\sigma_g(\theta_2)\|_F\leq\sqrt{2C_{R,M}}\|\theta_1-\theta_2\|,\quad\forall \theta_1,\theta_2\in\mathbb R^{d_\theta}\]
In particular, $\sigma_g$ is globally Lipschitz. 
\end{lemma}
\begin{proof}
Since $A_R(\theta)$ is symmetric and positive semidefinite, its principal square root is well-defined and satisfies $\sigma_g(\theta)\sigma_g(\theta)^\top=A_R(\theta)$. Fix $\theta_1,\theta_2\in\mathbb R^{d_\theta}$ and set $\xi_j:=\xi_R(\theta_j;\zeta^M)$ for $j=1,2$. Their joint covariance matrix is
\[\mathcal C:=\mathbb E\!\left[
\begin{pmatrix}
\xi_1\\\xi_2
\end{pmatrix}
\begin{pmatrix}\xi_1\\\xi_2
\end{pmatrix}^{\!\top}\right]=
\begin{pmatrix}
A_R(\theta_1)&\mathbb E[\xi_1\xi_2^\top]\\
\mathbb E[\xi_2\xi_1^\top]&A_R(\theta_2)
\end{pmatrix}.\]
The matrix $\mathcal C$ is positive semidefinite. Let $B_1$ and $B_2$ denote the two block rows of its principal square root:
\[\mathcal C^{1/2}
=\begin{pmatrix}
B_1\\
B_2
\end{pmatrix},
\qquad
B_1,B_2\in\mathbb R^{d_\theta\times2d_\theta}.\]
Since $\mathcal C=\mathcal C^{1/2}(\mathcal C^{1/2})^\top$, we have
\[B_jB_j^\top=A_R(\theta_j),\qquad j=1,2,\qquad B_1B_2^\top=\mathbb E[\xi_1\xi_2^\top].\]
Using $\operatorname{Tr}$ for the matrix trace, we obtain
\[
\begin{aligned}
\|B_1-B_2\|_F^2
&=
\operatorname{Tr}\!\left(
B_1B_1^\top+B_2B_2^\top
-B_1B_2^\top-B_2B_1^\top
\right)\\
&=
\operatorname{Tr}\!\left(
\mathbb E[
(\xi_1-\xi_2)(\xi_1-\xi_2)^\top
]
\right)\\
&=
\mathbb E\!\left[
\operatorname{Tr}\!\left(
(\xi_1-\xi_2)(\xi_1-\xi_2)^\top
\right)
\right]\\
&=
\mathbb E\|\xi_1-\xi_2\|^2.
\end{aligned}
\]
Applying the Araki--Yamagami inequality \cite[Theorem~1.2]{Zhang2025} to $B_1^\top$ and $B_2^\top$, and then using the mean-square Lipschitz estimate, gives
\[\begin{aligned}
\|\sigma_g(\theta_1)-\sigma_g(\theta_2)\|_F^2&=
\left\|(B_1B_1^\top)^{1/2}-(B_2B_2^\top)^{1/2}\right\|_F^2\\
&\leq2\|B_1-B_2\|_F^2\\
&=2\mathbb E\!\left[\|\xi_R(\theta_1;\zeta^M)-\xi_R(\theta_2;\zeta^M)\|^2\right]\\
&\leq2C_{R,M}\|\theta_1-\theta_2\|^2.\end{aligned}\]
Thus $\sigma_g$ is globally Lipschitz, with Lipschitz constant at most $\sqrt{2C_{R,M}}$.
\end{proof}

For a fixed localization radius $R>0$, we retain the subscript $R$ in $G_R$, $\bar g_R$, and $\Sigma_R$. Since these quantities explicitly encode the localization, we suppress the subscript $R$ in the associated state process $\Theta$ and value function $V$. Their dependence on $R$ through the localized dynamics is understood throughout the following analysis.

\section{The Learning-rate Control Problem}
\subsection{The exact discrete stochastic control problem}
Let us consider generally the one-step approximations. Let $\eta>0$ be the base training step and $T>0$ the training horizon. Here, $T$ is an algorithm virtual time coupled to the number of iterations. Assume that $K_\eta:=T/\eta\in\mathbb N$ be the number of iterations and set the grid points
\[
t_k:=k\eta,\qquad k=0,\ldots,K_\eta,\qquad
\mathbb T_\eta:=\{t_0,\ldots,t_{K_\eta}\}.
\]
Fix $M\in\mathbb N$ and let $\mathsf E:=(\mathbb R^q)^N$ be the single-path sample space. Let $(\Omega^\eta,\mathcal F^\eta,\mathbb P^\eta)$ be a probability space supporting an $\mathbb R^{d_\theta}$-valued initial random vector $\theta_0$ and mutually independent random vectors
\[\left\{\Delta W_{i,k}^{(m)}:i=0,\ldots,N-1,\quad k\geq1,\quad m=1,\ldots,M\right\},\]
independent of $\theta_0$, with $\Delta W_{i,k}^{(m)}\sim\mathcal N(0,\Delta s_i I_q)$ denotes the Brownian-motion increment sampled at the k-th iteration updates. Let $\omega^{\eta}\in\Omega^{\eta}$ denote a realization of the training process. Define
\[\zeta_k^{(m)}
:=\bigl(\Delta W_{0,k}^{(m)},\ldots,\Delta W_{N-1,k}^{(m)}\bigr)\in\mathsf E,
\qquad\zeta_k^M:=\bigl(\zeta_k^{(1)},\ldots,\zeta_k^{(M)}\bigr)\in\mathsf E^M,\]
and let $\mathbb{F}^{\eta}:=\{\mathcal{F}^{\eta}_k:k=0,\cdots, K_{\eta}\}$  representing all information carried by the underlying random sources, with
\[
\mathcal F_0^\eta:=\sigma(\theta_0),\qquad
\mathcal F_k^\eta
:=\sigma(\theta_0,\zeta_1^M,\ldots,\zeta_k^M),
 k=1,\ldots,K_\eta.
\]
Then the mini-batches $(\zeta_k^M)_{k\geq1}$ are independent and identically distributed, and $\zeta_{k+1}^M$ is independent of $\mathcal F_k^\eta$ for $k=0,\ldots,K_\eta-1$. Let $0<u_{\min}<u_{\max}<\infty$ and set $U:=[u_{\min},u_{\max}]$. For $k=0,\ldots,K_\eta-1$, define
\[
\mathcal U_k^\eta:=
\left\{
u=(u_j)_{j=k}^{K_\eta-1}:
u_j\text{ is $U$-valued and $\mathcal F_j^\eta$-measurable
for every }j
\right\}.
\]
Thus, $u_k$ is chosen before observing $\zeta_{k+1}^M$. Fix $u_\circ\in U$ as the value used to extend controls to indices before their starting index.

Fix $R>0$. Define a measurable function $h_\eta:\mathbb T_\eta\times\mathbb R^{d_\theta}\times U\times\mathsf E^M\longrightarrow\mathbb R^{d_\theta}$ as
\[h_\eta(t,\theta,u,\zeta):=-\eta uG_R(\theta;\zeta).\]
For $k=0,\cdots,K_{\eta}$ and $u\in\mathcal U_j^\eta$, define the controlled parameter process $\{\theta_j^{k,\theta,u} :j=k,\cdots,K_\eta\}$ by
\begin{equation}
\label{discreteSGD}
\theta_{j+1}^{k,\theta,u}=\theta_j^{k,\theta,u}+h_\eta(t_j,\theta_j^{k,\theta,u},u,\zeta_{j+1}^M),\qquad \theta_k^{k,\theta,u}=\theta,
\end{equation}
Let $\widetilde{\mathcal U}_k^\eta$ denote the Borel Markov subclass: a control $u\in\mathcal U_k^\eta$ belongs to $\widetilde{\mathcal U}_k^\eta$ if there exist Borel maps $\mu_{\eta,j}:\mathbb R^{d_\theta}\to U$, $j=k,\ldots,K_\eta-1$, such that
\[u_j=\mu_{\eta,j}(\theta_j^{k,\theta,u})\qquad \mathbb P^\eta\text{-almost surely}.\]
Define the terminal cost of the discrete-control problem by
\begin{equation}
\label{discrete-problem}
J^\eta(k,\theta;u):=\int_{\Omega^{\eta}}
\mathbb E_{\zeta}\!\left[\ell(\theta_{K_\eta}^{k,\theta,u}(\omega^{\eta});\zeta)\right]\mathbb{P}^{\eta}(d\omega^{\eta})=\mathbb{E}^{\mathbb{P}^{\eta}}[L(\theta_{K_\eta}^{k,\theta,u}(\omega^{\eta}))],
\end{equation}
Then we have the value function
\[V_k^\eta(\theta):=\inf_{u\in\mathcal U_k^\eta}J^\eta(k,\theta;u).\]
\begin{remark}
    For fixed \((k,\theta)\) and an admissible control \(u\), each realization \(\omega^\eta\in\Omega^\eta\) on the training probability space \((\Omega^\eta,\mathcal F^\eta,\mathbb P^\eta)\) determines a terminal parameter \(\vartheta=\theta_{K_\eta}^{k,\theta,u}(\omega^\eta)\) through the SGD recursion. With \(\vartheta\) held fixed, its population loss is \(L(\vartheta)=\mathbb E^{\mathbb P}[\ell(\vartheta;\zeta)]\), where the expectation averages over the BSDE path input \(\zeta\) on \((\Omega,\mathcal F,\mathbb P)\).
\end{remark}
The following one-step moment estimates lemma characterize the conditional moments of the SGD transition, yielding asymptotic expansions of the one-step drift and diffusion terms of the continuous model.
\begin{lemma}
\label{onestepestimate}
Suppose Assumption~\ref{assumptionBSDE} holds. Fix $R>0$ and $\eta_0>0$. There exists a constant $C_R<\infty$ such that, for every $M\in\mathbb N$, every $0<\eta\leq\eta_0$ with $K_\eta=T/\eta\in\mathbb N$, and every $(k,\theta,u)\in\{0,\ldots,K_\eta-1\}\times\mathbb R^{d_\theta}\times U,$ we have
\begin{align*}
\mathbb E^{\mathbb P^\eta}\!\left[h_\eta(t_k,\theta,u,\zeta_{k+1}^M))\right]&=-\eta u\bar g_R(\theta),\\\operatorname{Cov}^{\mathbb P^\eta}\!\left(h_\eta(t_k,\theta,u,\zeta_{k+1}^M))\right)&=\frac{\eta^2u^2}{M}\Sigma_R(\theta),\\\mathbb E^{\mathbb P^\eta}\!\left[|h_\eta(t_k,\theta,u,\zeta_{k+1}^M))|^3\right]&\leq C_R\eta^3.
\end{align*}
The constant $C_R$ depends only on $R$, $U$ and the fixed model parameters.
\end{lemma}

\begin{proof}
The first two identities follow from the definition of $h_\eta$ and \eqref{localidentity}. By \eqref{estimateBSDE}, we have $C_{R,3}:=\mathbb E\!\left[\underset{\vartheta\in\overline B_{R+1}}{sup}|g(\vartheta;\zeta)|^3\right]<\infty.$ Jensen's inequality and the cutoff properties give
\begin{align*}
\sup_{\theta\in\mathbb R^{d_\theta}}
\mathbb E\!\left[|G_R(\theta;\zeta^M)|^3\right]
\leq \frac1M\sum_{m=1}^M\mathbb E\!\left[\sup_{\vartheta\in\overline B_{R+1}}
|g(\vartheta;\zeta^{(m)})|^3\right]=C_{R,3}.
\end{align*}
Hence, $\mathbb E^{\mathbb P^\eta}\!\left[|h_\eta(t_k,\theta,u,\zeta_{k+1}^M)|^3\right]=\eta^3|u|^3\mathbb E\!\left[|G_R(\theta;\zeta^M)|^3\right]\leq \eta^3u_{\max}^3C_{R,3}\leq C_R\eta^3.$
\end{proof}

The theorem below proves the discrete Bellman equation. As a corollary, it is sufficient to restrict attention to Markovian feedback controls for attaining the global optimal cost, without considering history-dependent admissible controls.

\begin{theorem}
\label{thm:exact-discrete-bellman}
Suppose Assumption~\ref{assumptionBSDE} holds. For $k=0,\ldots,K_\eta$, $V_k^\eta$ is finite and continuous. Moreover, we have the following discrete Bellman equation
\[V_{K_\eta}^\eta=L,\quad V_k^\eta(\theta)
=\min_{u\in U} \mathbb E^{\mathbb P^\eta}\!\left[
V_{k+1}^\eta\bigl( \theta+h_\eta(t_k,\theta,u,\zeta_{k+1}^M)\bigr)\right],
k=K_\eta-1,\ldots,0.\]
Then there exists Borel selectors $\mu_{\eta,j}^*:\mathbb R^{d_\theta}\to U$ such that $\{u_j=\mu_{\eta,j}^*(\theta_j^{k,\theta,u}), j=k,\ldots,K_\eta-1.\}$ is the optimal feedback control, and $V_k^\eta(\theta)=\underset{u\in\widetilde{\mathcal U}_k^\eta}{min}J^\eta(k,\theta;u).$
\end{theorem}

\begin{proof}
Fix $R$, $M$ and $\eta$. By Lemma~\ref{BSDElemma}, $L$ is nonnegative and continuous. According to lemma~\ref{lem:loss-growth-ui} we have for every admissible control $u$,
\[
\mathbb E^{\mathbb P^\eta}\!\left[
L(\theta_{j+1}^{k,\theta,u})\mid\mathcal F_j^\eta
\right]
\le L(\theta_j^{k,\theta,u})+C.
\]
Iteration starting from $k$ and taking expectation gives
\[
\mathbb E^{\mathbb P^\eta}
\!\left[L(\theta_j^{k,\theta,u})\right]
\le L(\theta)+(j-k)C,
\qquad j=k,\ldots,K_\eta.
\]
Consequently, all admissible costs are finite and $0\le V_k^\eta(\theta)\le L(\theta)+(K_\eta-k)C.$ Moreover, $V_k^\eta=L$ on $B_{R+1}^c$, where the state is constant. Together with boundedness of $L$ on $\overline B_{R+1}$, this shows that $V_k^\eta-L$ is globally bounded.

We now proceed by backward induction, starting from $V_{K_\eta}^\eta=L$. Suppose that the Bellman identities and Borel minimizing selectors have been established at all indices greater than $k$. Define $F_k^\eta(\vartheta,u):=\mathbb E^{\mathbb P^\eta}\!\left[
V_{k+1}^\eta\bigl(\vartheta+h_\eta(t_k,\vartheta,u,\zeta_{k+1}^M)\bigr)\right].$

If $(\vartheta_n,u_n)\to(\vartheta,u)$, the update map’s almost-sure continuity yields convergence of next states. By Lemma~\ref{lem:loss-growth-ui}, losses are uniformly integrable. Since \(V_{k+1}^\eta-L\) is bounded, continuation values inherit uniform integrability. Combining continuity of \(V_{k+1}^\eta\) with Vitali’s convergence theorem gives
\[F_k^\eta(\vartheta_n,u_n)\longrightarrow F_k^\eta(\vartheta,u).\]
thus \(F_k^\eta\) is jointly continuous. As U is compact, \(\underset{u\in U}{min}F_k^\eta(\theta,u)\) is continuous. The measurable maximum theorem then yields a Borel minimizing selector \(\mu_{\eta,k}^*\).

For any $u\in\mathcal U_k^\eta$, the Bellman inequalities at later indices and iterated conditional expectations give
\[
J^\eta(k,\theta;u)
\ge
\mathbb E^{\mathbb P^\eta}
\!\left[F_k^\eta(\theta,u_k)\right]
\ge \min_{u\in U}F_k^\eta(\theta,u).
\]
For the feedback control $\{u_j^*=\mu_{\eta,j}^*\bigl(\theta_j^{k,\theta,u^*}\bigr);j=k,\ldots,K_\eta-1\}$, borel measurability of the selectors and the adapted state recursion ensure that $u^*\in\widetilde{\mathcal U}_k^\eta$. The minimizing property of the selectors makes both inequalities equalities. Hence
\[V_k^\eta(\theta)=J^\eta(k,\theta;u^*)=\min_{u\in\widetilde{\mathcal U}_k^\eta}J^\eta(k,\theta;u).\]
This proves the Bellman identity, continuity and feedback optimality at index $k$, completing the induction.
\end{proof}
For the state sequence generated by \eqref{discreteSGD} under these selectors, define the piecewise constant control
\[u_t^\eta:=\mu_{\eta,j}^*(\theta_j^{k,\theta,u}),
\qquad
t\in[t_j,t_{j+1}),\quad j=k,\ldots,K_\eta-1.\]

\subsection{Controlled SDE for the continuous parameter process}
Let $\lambda$ denote Lebesgue measure on $[0,T]$. For a Polish space $E$, let $\mathbf M_+(E)$ denote the finite nonnegative Borel measures on $E$, equipped with the weak topology. Write $\mathcal P(U)$ for the probability measures on $U$ and define the set of relaxed control as
\[
Q:=\left\{
q\in\mathbf M_+([0,T]\times U):
q(A\times U)=\lambda(A)
\text{ for every Borel }A\subset[0,T]
\right\}.
\]
Since $U$ is compact and the time marginal is fixed, $Q$ is compact and Polish. Each $q\in Q$ admits a Borel probability kernel $r\mapsto q_r\in\mathcal P(U)$ such that $q(dr,dv)=dr\,q_r(dv).$

For $t\in[0,T]$, define the canonical filtration by
\[\mathscr Q_t:=\sigma\left\{q\longmapsto\int_{[0,t]\times U}\varphi(r,v)\,q(dr,dv):
\varphi\in C([0,T]\times U)\right\}.\]
Let $\delta_v$ denote the Dirac measure at $v\in U$. Define the set of strict controls as
\[Q^0:=\left\{q\in Q:q(dr,dv)=dr\,\delta_{u(r)}(dv)
\text{ for some Borel measurable }u:[0,T]\to U\right\}.\]

Let $\widetilde\Omega=C([0,T],\mathbb R^{d_\theta})$ carry Wiener measure $\widetilde{\mathbb P}$ and the canonical process $B_s(\omega):=\omega_s$. Let $\mathcal N^{\widetilde{\mathbb P}}$ denote the collection of all subsets of $\widetilde{\mathbb P}$-null Borel sets. For $t\in[0,T]$, define
\begin{equation}
\label{eq:shifted-filtration}
\widetilde{\mathcal F}_{r}^t:=
\sigma(B_{\iota }-B_t:t\leq \iota \leq r)\vee\mathcal N^{\widetilde{\mathbb P}},
\quad r\in[t,T],
\end{equation}
and write $\widetilde{\mathbb F}^{\,t}:=\bigl(\widetilde{\mathcal F}_r^t\bigr)_{r\in[t,T]},\widetilde{\mathbb E}
:=\mathbb E^{\widetilde{\mathbb P}}.$ Let $\mathcal U_t$ denote the $U$-valued, $\widetilde{\mathbb F}^{\,t}$-progressively measurable controls on $[t,T]$. For $u\in\mathcal U_t$, set $u_r=u_\circ$ for $0\leq r<t$ and define
\[
q^u:\widetilde\Omega\to Q,\qquad
q^u(\omega)(dr,dv)
:=dr\,\delta_{u_r(\omega)}(dv).
\]
Then $q^u$ is $\widetilde{\mathcal F}_T^t$-measurable and takes values in $Q^0$ almost surely.

For $\eta\in[0,\bar\eta]$, $(t,\theta)\in[0,T]\times\mathbb R^{d_\theta}$ and $u\in\mathcal U_t$, set $\Theta_r^{\eta;t,\theta,u}=\theta$ for $r\in[0,t]$. For $r\in[t,T]$, let the state satisfy
\begin{equation}
\label{eq:localized-SME}
\Theta_r^{\eta;t,\theta,u}=
\theta-\int_t^r u_{\iota }\bar g_R\bigl(\Theta_{\iota}^{\eta;t,\theta,u}\bigr)\,d\iota
+\sqrt{\eta}\int_t^r u_{\iota}\sigma_g\bigl(\Theta_{\iota}^{\eta;t,\theta,u}\bigr)\,dB_{\iota}.
\end{equation}
Note that this SDE form has been developed in\cite{LiTaiE2019} for neural networks and in \cite{CaoGuo2023} for GANs training. For $\eta=0$, this is a pathwise controlled ordinary differential equation, with any randomness entering through $u$. We suppress the dependence on $R$ and $M$, and write $\Theta_r^{t,\theta,u}:=\Theta_r^{\eta;t,\theta,u}$ when $\eta$ is fixed. The following estimates are uniform over $\eta\in[0,\bar\eta],\bar{\eta}<\infty$; see~\cite{KaratzasShreve1991}.

\begin{proposition}\label{prop:SME-wellposed}
Under Assumption~\ref{assumptionBSDE}, equation~\eqref{eq:localized-SME} has a unique strong solution for every $\eta\in[0,\bar\eta]$ and every admissible control. Moreover, for every $p\ge2$, there exists a constant $C_p$ such that
\begin{equation}\label{eq:SME-moment}
\sup_{0\le\eta\le\bar\eta}
\sup_{u\in\mathcal U_t}
\widetilde{\mathbb E}\left[\sup_{0\le s\le T}
\left|\Theta_s^{\eta;t,\theta,u}\right|^p
\right]\le C_{p}(1+|\theta|^p).
\end{equation}
\end{proposition}
Fix $\eta\in[0,\bar\eta]$. For $(t,\theta)\in[0,T]\times\mathbb R^{d_\theta}$ and $u\in\mathcal U_t$, define
\begin{equation}\label{strongvalue}
J(t,\theta;u):=\widetilde{\mathbb E}\!\left[L\bigl(\Theta_T^{\eta;t,\theta,u}\bigr)
\right],\qquad V^{\mathrm S,\eta}(t,\theta):=
\inf_{u\in\mathcal U_t}J(t,\theta;u).
\end{equation}
To compare strong and relaxed control rules, we represent both on $C([0,T],\mathbb R^{d_\theta})\times Q$, with canonical coordinates $(\Theta,q)$. For each $u\in\mathcal U_t$, let
\begin{equation}\label{strongrules}
\mathcal P_S^\eta(t,\theta)
:=\{\overline{\mathbb P}^{\,u}:=\widetilde{\mathbb P}\circ\bigl(\Theta^{\eta;t,\theta,u},q^u\bigr)^{-1}:u\in\mathcal U_t\}.
\end{equation}
Thus $\overline{\mathbb P}^{\,u}$ records the joint law of the state trajectory and the control measure generated by $u$. The pushforward identity gives
\[J(t,\theta;u)=\mathbb E^{\overline{\mathbb P}^{\,u}}[L(\Theta_T)].\]
Taking the infimum over the induced laws yields the equivalent
representation
\begin{equation}\label{strongcontrol}
V^{\mathrm S,\eta}(t,\theta)
=\inf_{\overline{\mathbb P}\in\mathcal P_S^\eta(t,\theta)}
  \mathbb E^{\overline{\mathbb P}}[L(\Theta_T)].
\end{equation}
Under each strong control rule, the control coordinate belongs to $Q^0$ almost surely. To study weak limits of such rules, we next allow the control coordinate to take values in $Q$ and describe
the joint dynamics of $(\Theta,q)$ through a controlled martingale
problem. 

\subsection{Verification of the weak-DPP structure}
Fix $\eta\in[0,\bar\eta]$ and $t\in[0,T]$. Let $\widetilde{\mathbb{F}}^{t,0}$ denote the raw shifted filtration generated by the Brownian increments,
\[\widetilde{\mathcal{F}}_r^{t,0}:=\sigma\big(B_s-B_t: t\le s\le r\big),\quad r\in[t,T].\]
Recall that $\widetilde{\mathcal{F}}_r^t = \widetilde{\mathcal{F}}_r^{t,0}\vee\mathcal{N}^{\widetilde{\mathbb{P}}}$. Define
\[
\mathcal{T}_{[t,T]}^t:=\big\{\tau:\widetilde{\Omega}\to[t,T]: \{\tau\le r\}\in\widetilde{\mathcal{F}}_r^t \text{ for every } r\in[t,T]\big\}.
\]
For $\tau\in\mathcal{T}_{[t,T]}^t$, the information available at $\tau$ is given by
\[
\widetilde{\mathcal{F}}_\tau^t:=\big\{A\in\widetilde{\mathcal{F}}_T^t: A\cap\{\tau\le r\}\in\widetilde{\mathcal{F}}_r^t \text{ for every } r\in[t,T]\big\}.
\]
For pathwise concatenation, choose a $U$-valued and $\widetilde{\mathbb{F}}^{t,0}$-progressively measurable representative $u^0$ of each $u\in\mathcal{U}_t$, and a $\widetilde{\mathbb{F}}^{t,0}$-stopping time $\tau^0$ representing $\tau$, such that $u^0 = u ,dr\otimes\widetilde{\mathbb{P}}\text{-a.e.};\tau^0 = \tau , \widetilde{\mathbb{P}}\text{-a.s.}$ Fix $\omega\in\widetilde{\Omega}$, set $\iota=\tau^0(\omega)$, and define
\[(\omega\otimes_\iota \omega')(r):=
\begin{cases}
\omega(r), & 0\le r\le \iota,\\
\omega(\iota)+\omega'(r)-\omega'(\iota), & \iota<r\le T.
\end{cases}\]
With the history $\omega$ fixed up to $\iota$, the continuation of $u$ is the $\widetilde{\mathbb{F}}^{\iota,0}$-progressively measurable control 
\begin{equation}
\label{control}
    u_r^{\iota,\omega}(\omega'):=u_r^{0}\big(\omega\otimes_\iota \omega'\big).
\end{equation}
This construction uses the raw stopping-time and nonanticipative path representations of Claisse, Talay and Tan\cite{Claisse2016}.

Finally, two controls $u, v \in \mathcal{U}_t$ agree on $[t, \tau]$ if $\widetilde{\mathbb{E}}\left[\int_{t}^{\tau} \mathbf{1}_{\{u_r \neq v_r\}} dr\right] = 0.$ For such controls, pathwise uniqueness of the localized state equation with the same initial state and Brownian motion, gives
\[
\widetilde{\mathbb{P}}\left(\Theta_{r\wedge \tau}^{\eta;t,\theta;u} = \Theta_{r\wedge \tau}^{\eta;t,\theta;v} \text{ for every } r \in [t,T]\right) = 1.
\]

The following propositions verify the hypotheses of \cite[Theorem~3.5]{BouchardTouzi2011}. 
\begin{proposition}
\label{prop:weak-dpp-structure}
Fix $(t,\theta)\in[0,T]\times\mathbb R^{d_\theta}$ and $\tau\in\mathcal T^t_{[t,T]}$.
\begin{enumerate}
\item For every $u\in\mathcal U_t$, the state $\Theta^{\eta;t,\theta,u}$ is continuous and $\widetilde{\mathbb F}^{\,t}$-progressively measurable.
\item If $u,v\in\mathcal U_t$ agree on $[t,\tau]$, their states agree up to $\tau$. If they also agree on $(\tau,T]\times A$ for $A\in\widetilde{\mathcal F}_\tau^t$, their entire state paths agree on $A$.
\item For every finite $\widetilde{\mathcal F}_\tau^t$-measurable partition $(A_i)_{i=1}^n$ and $u,v^1,\ldots,v^n\in\mathcal U_t$,
\[u\mathbf1_{[t,\tau]}
+\mathbf1_{(\tau,T]}\sum_{i=1}^n v^i\mathbf1_{A_i}
\in\mathcal U_t.\]
\end{enumerate}
\end{proposition}

\begin{proof}
The first two assertions follow from strong well-posedness and pathwise uniqueness. The pasted control in the third assertion is $U$-valued and $\widetilde{\mathbb F}^{\,t}$-progressively measurable.
\end{proof}

\begin{proposition}
The following assertions hold.
\begin{enumerate}
\item Fix $(t,\theta)\in[0,T]\times\mathbb R^{d_\theta}$, $u\in\mathcal U_t$, and $\tau\in\mathcal T^t_{[t,T]}$. For $\widetilde{\mathbb P}$-almost every $\omega$, with $\iota=\tau^0(\omega)$ and $u^{\iota,\omega}$ as defined in \eqref{control}, the pseudo-Markov property yields
\begin{equation}\label{costidentity}
\widetilde{\mathbb E}\!\left[
  L\bigl(\Theta_T^{\eta;t,\theta;u}\bigr)
  \,\middle|\,\widetilde{\mathcal F}_\tau^t
\right](\omega)=J\bigl(\iota,\Theta_\iota^{\eta;t,\theta;u}(\omega);
       u^{\iota,\omega}\bigr).
\end{equation}
\item For every compact $K\subset\mathbb R^{d_\theta}$, set $C_K:=\max\left\{R+1,\sup_{\theta\in K}|\theta|\right\}.$ Then
\begin{equation}
\label{terminal_cost_bound}
\sup_{\theta\in K}\sup_{t\in[0,T]}\sup_{u\in\mathcal U_t}
\bigl\|L(\Theta_T^{\eta;t,\theta,u})\bigr\|_
{L^\infty(\widetilde{\mathbb P})}
\leq
\sup_{|\theta|\leq C_K}L(\theta)<\infty.
\end{equation}
Thus these terminal costs are uniformly integrable, and $V$ is finite and locally bounded.
\end{enumerate}
\end{proposition}

\begin{proof}
Stopping a solution at its first hitting time of the boundary and holding it constant thereafter gives another solution, which agrees with the original one by pathwise uniqueness. A solution started in $B_{R+1}^c$ is constant. Hence
\begin{equation}\label{eq:continuous-reachable-ball}
\sup_{0\leq \iota\leq T}|\Theta_\iota^{\eta;t,\theta,u}|
\leq\max\{|\theta|,R+1\}
\qquad\text{almost surely}.
\end{equation}
Continuity of $L$ gives \eqref{terminal_cost_bound}, uniform integrability and local boundedness of $V$. Applying the pseudo-Markov property of \cite{Claisse2016} to a bounded truncation of $L$ agreeing with it on the reachable ball gives \eqref{costidentity}. 

For fixed $u\in\mathcal U_0$, SDE stability gives for $(t_n,\theta_n)\to(t,\theta)$ we have
\[\Theta_T^{\eta;t_n,\theta_n,u}\to \Theta_T^{\eta;t,\theta,u},\quad \widetilde{\mathbb P}-\textit{a.s.}\]
The same pathwise bound places these states in a common compact ball, where $L$ is bounded and continuous. Therefore $J(\cdot,\cdot;u)$ is continuous. By Lemma~\ref{BSDElemma}, $L$ is Lipschitz on every compact ball. For initial states in a compact set, taking costs and then infima therefore gives the same local modulus for $V$. 
\end{proof}
Fix \(\eta\in[0,\bar\eta]\) and write \(V:=V^{\mathrm S,\eta}\) for the strong value function defined in \eqref{strongcontrol}. Throughout this theorem, expectations are taken under the Wiener measure \(\widetilde{\mathbb P}\).  Let $V_*$ and $V^*$ denote its lower and upper semicontinuous envelopes on $[0,T]\times\mathbb R^{d_\theta}$. 

\begin{theorem}[Dynamic programming]
For every $(t,\theta)$ and every family $\{\tau^u:u\in\mathcal U_t\}\subset\mathcal T^t_{[t,T]}$,
\begin{equation}\label{dpp1}
V(t,\theta)\ge\inf_{u\in\mathcal U_t}
\widetilde{\mathbb E}[V_*(\tau^u,\Theta_{\tau^u}^{\eta;t,\theta,u})].
\end{equation}
For every lower semicontinuous function $\varphi$ with $V\le\varphi$,
\begin{equation}\label{dpp2}
V(t,\theta)\le\inf_{u\in\mathcal U_t}
\widetilde{\mathbb E}[\varphi(\tau^u,\Theta_{\tau^u}^{\eta;t,\theta,u})].
\end{equation}
The latter expectations are well defined in $\mathbb R\cup\{+\infty\}$. Since $V$ is continuous, these inequalities imply the exact identity $V(t,\theta)=\inf_{u\in\mathcal U_t}
\widetilde{\mathbb E}[V(\tau^u,\Theta_{\tau^u}^{\eta;t,\theta,u})].$
\end{theorem}

\begin{proof}
We first prove that $V=V^{\mathrm S,\eta}$ is jointly continuous in $(t,\theta)$. For $u\in\mathcal U_0$, write
$X_r^{\theta,u}:=\Theta_r^{\eta;0,\theta;u}$. Since the coefficients of \eqref{eq:localized-SME} are time homogeneous, shifting the Brownian increments and their progressively measurable controls to time zero gives
\[
V(t,\theta)
=\inf_{u\in\mathcal U_0}
  \widetilde{\mathbb E}\!\left[L\bigl(\Theta^{\eta;0,\theta;u}_{T-t}\bigr)\right].
\]
Here every control on $[0,T-t]$ can be extended to $[0,T]$ by setting it equal to $u_\circ$ after $T-t$. Thus the same control class can be used for all starting times.

Fix $R'>R+1$ and let $\theta,\theta'\in\overline B_{R'}$. Since the drift and diffusion vanish on $B_{R+1}^c$, continuity of the state paths and pathwise uniqueness imply that the corresponding states remain in $\overline B_{R'}$ almost surely. Moreover, the initial-state stability and time-increment estimates for \eqref{eq:localized-SME} give
\[\sup_{u\in\mathcal U_0}
\widetilde{\mathbb E}\!\left[
  \bigl|\Theta^{\eta;0,\theta;u}_{T-t}-\Theta^{\eta;0,\theta;u}_{T-t'}\bigr|^2\right]\le C\bigl(|\theta-\theta'|^2+|t-t'|\bigr),
\qquad t,t'\in[0,T].\]
Since $L$ is bounded and uniformly continuous on $\overline B_{R'}$, this estimate and Chebyshev's inequality yield
\[\begin{aligned}
|V(t,\theta)-V(t',\theta')|
&\le \sup_{u\in\mathcal U_0}
\widetilde{\mathbb E}\!\left[
  \left|L\bigl(\Theta^{\eta;0,\theta;u}_{T-t}\bigr)
       -L\bigl(\Theta^{\eta;0,\theta';u}_{T-t'}\bigr)\right|\right]\longrightarrow 0
\end{aligned}\]
as $(t',\theta')\to(t,\theta)$. Since $R'>R+1$ was arbitrary, $V$ is continuous on $[0,T]\times\mathbb R^{d_\theta}$.In particular, $V_*=V=V^*$.

Apply the cited weak DPP(\cite{BouchardTouzi2011},Theorem~3.5) to the reward $-L$ and value $-V$. Its upper semicontinuous minorant becomes a lower semicontinuous majorant after this sign change. The reachable-ball bound verifies the required boundedness and integrability. Finally set $\varphi=V$ and use $V_*=V$.
\end{proof}

\subsection{Viscosity HJB characterization and comparison}
Suppose Assumption~\ref{assumptionBSDE} holds and fix $\eta\in[0,\bar\eta]$.  For matrices of equal size, write $A:B:=\operatorname{Tr}(A^\top B)$. For $\phi\in C^{1,2}((0,T)\times\mathbb R^{d_\theta})$ and $u\in U$, define the spatial and space-time generators by
\begin{align*}
\mathcal A_\eta^u\phi(t,\theta)
&=
-u\bar g_R(\theta)\cdot D_\theta\phi(t,\theta)
+\frac{\eta u^2}{2}
A_R(\theta):D_\theta^2\phi(t,\theta),\\
\mathcal L_\eta^u\phi(t,\theta)
&=
\partial_t\phi(t,\theta)+\mathcal A_\eta^u\phi(t,\theta).
\end{align*}
For $\theta,p\in\mathbb R^{d_\theta}$ and symmetric $A\in\mathbb R^{d_\theta\times d_\theta}$, define
\begin{equation}\label{eq:localized-Hamiltonian}
H_\eta(\theta,p,A):=\sup_{u\in U}\left\{u\bar g_R(\theta)\cdot p
-\frac{\eta u^2}{2}A_R(\theta):A\right\}.
\end{equation}
Then
\[-\partial_t\phi+H_\eta(\theta,D_\theta\phi,D_\theta^2\phi)=-\inf_{u\in U}\mathcal L_\eta^u\phi.\]

\begin{theorem}[Viscosity HJB characterization]
\label{thm:viscosity-characterization}
The value function of strong control formulation $V=V^{\mathrm S,\eta}$ is a continuous viscosity solution of
\begin{equation}\label{eq:localized-HJB}
\begin{cases}
-\partial_t V
+H_\eta(\theta,D_\theta V,D_\theta^2V)=0,
&(t,\theta)\in(0,T)\times\mathbb R^{d_\theta},\\
V(T,\theta)=L(\theta),
&\theta\in\mathbb R^{d_\theta}.
\end{cases}
\end{equation}
\end{theorem}

\begin{proof}
Apply the DPP and It\^o's formula up to the exit from a small space-time neighborhood, as in \cite[Section~5.2]{BouchardTouzi2011}. Finally, $V(T,\theta)=L(\theta)$ and the previously established continuity gives the terminal condition.
\end{proof}

\begin{proposition}[Comparison principle]
\label{prop:comparison}
Let $w$ and $z$ be locally bounded upper and lower semicontinuous functions, respectively, on $(0,T]\times\mathbb R^{d_\theta}$. Suppose they are a viscosity subsolution and supersolution, respectively, of the equation in \eqref{eq:localized-HJB} on $(0,T)\times\mathbb R^{d_\theta}$, and
\[
w(T,\theta)\leq z(T,\theta),
\qquad \theta\in\mathbb R^{d_\theta}.
\]
Then $w\leq z$ on $(0,T]\times\mathbb R^{d_\theta}$. If both functions extend continuously to $t=0$, comparison also holds on $[0,T]\times\mathbb R^{d_\theta}$.
\end{proposition}

\begin{proof}
The Lipschitz bounds on $\bar g_R$ and $\sigma_g$, together with compactness of $U$, give the spatial structure condition for $H_\eta$; see \cite[Example~3.6]{CrandallIshiiLions1992}.

For $|\theta|>R+1$, both coefficients vanish and the equation reduces to $-\partial_t v=0$. Spatial localization and the one-dimensional viscosity monotonicity property, together with semicontinuity at $T$, give
\[
w(t,\theta)
\leq w(T,\theta)
\leq z(T,\theta)
\leq z(t,\theta).
\]
For $r\in(0,T)$, the functions are bounded on $[r,T]\times\overline B_{R+2}$, with ordered terminal and lateral boundary values. After time reversal, the comparison argument of \cite[Theorem~8.2]{CrandallIshiiLions1992} yields $w\leq z$ on $(r,T]\times B_{R+2}$. Together with the exterior ordering, letting $r\downarrow0$ proves the result. Continuous extension gives comparison at $t=0$.
\end{proof}
Consequently, $V$ is the unique continuous viscosity solution of \eqref{eq:localized-HJB} on $[0,T]\times\mathbb R^{d_\theta}$. The following proposition constitutes a standard verification argument: we use a smooth solution $V$ of the HJB equation to construct a feedback control and verify its optimality.

\begin{proposition}
Suppose that $V\in C^{1,2}([0,T]\times\mathbb R^{d_\theta})$. For each $(t,\theta)\in[0,T]\times\mathbb R^{d_\theta}$, set
\[
a:=\bar g_R(\theta)\cdot D_\theta V(t,\theta),
\qquad
b:=\eta A_R(\theta):D_\theta^2V(t,\theta).
\]
A Borel maximizer in \eqref{eq:localized-Hamiltonian} evaluated at the derivatives of $V$, is
\[
\mu^*(t,\theta):=
\begin{cases}
\min\{u_{\max},\max\{u_{\min},a/b\}\},
&b>0,\\
u_\circ,
&a=b=0,\\
u_{\max},
&b\leq0,\quad
a>\dfrac b2(u_{\min}+u_{\max}),\\
u_{\min},
&\text{otherwise}.
\end{cases}
\]
For a given initial pair $(t,\theta)$, suppose there exists $u^*\in\mathcal U_t$ satisfying
\[u_r^*=\mu^*\bigl(r,\Theta_r^{t,\theta;u^*}\bigr),
\qquad dr\otimes\widetilde{\mathbb P}\text{-almost everywhere}.
\]
Then $u^*$ is optimal and $J(t,\theta;u^*)=V(t,\theta)$.
\end{proposition}

\begin{proof}
Maximize \(au-\frac12 bu^2\) on U. For \(b>0\), truncate \(a/b\) into U; for \(b\le0\), take an endpoint of U, with \(u_\circ\) selected when \(a=b=0\). Continuity of \(a,b\) yields Borel measurability of \(\mu^*\).

The HJB equation gives \(\mathcal L_\eta^u V\ge0\) for all \(u\in U\) and \(\mathcal L_\eta^{\mu^*}V=0\). By \eqref{eq:continuous-reachable-ball}, the state remains in a deterministic compact ball, and smoothness of V makes the stochastic integral in Itô’s formula a square-integrable martingale. For all \(u\in\mathcal U_t\), 
\[J(t,\theta;u)-V(t,\theta)=
\widetilde{\mathbb E}\!\left[\int_t^T\mathcal L_\eta^{u_s}V
\bigl(s,\Theta_s^{t,\theta;u}\bigr)\,ds\right]\geq0.\]
Equality holds for \(u^*\), establishing optimality.
\end{proof}

\section{Convergence of the discrete value functions}
\label{sec:value-convergence}
Throughout this section, we allow the noise parameter $\eta$ to vary in $[0,\bar\eta]$ with $\bar\eta<\infty$.  We suppress $R$ in most notation, and restore it in the final corollary to make the scope of the result explicit.

\subsection{Relaxed control rules and equality of values}
Let $\mathcal D^{d_\theta}:=D([0,T],\mathbb R^{d_\theta})$ carry the Skorokhod $J_1$ topology. On $\bar\Omega:=\mathcal D^{d_\theta}\times Q$, let $(\Theta,q)$ denote the canonical coordinates and define
\[\bar{\mathcal F}_t:=\sigma\left\{\Theta_r,\,
\int_{[0,r]\times U}\varphi(\iota,v)\,q(d\iota,dv):0\le r\le t,
\varphi\in C([0,T]\times U)\right\}.\]
For a starting pair $(t,\theta)\in[0,T]\times\mathbb R^{d_\theta}$, use the prescribed extensions
\[\Theta_r=\theta,\qquad 0\leq r\leq t,\qquad q(dr,dv)=dr\,\delta_{u_\circ}(dv)\quad\text{on }[0,t]\times U.\]
For $\eta\in[0,\bar\eta]$ and $\phi\in C_b^{1,2}([0,T]\times\mathbb R^{d_\theta})$, recall the space-time generator
\begin{equation}\label{generator}
\mathcal L_\eta^v\phi(t,\theta)=
\partial_t\phi(t,\theta)-v\bar g_R(\theta)\cdot D_x\phi(t,\theta)
+\frac{\eta v^2}{2}A_R(\theta):D_\theta^2\phi(t,\theta).
\end{equation}
Define the process $(C_r^{\phi,t,\eta})_{r\in[t,T]}$ by 
\begin{equation}\label{martingale-process}
C_r^{\phi,t,\eta}:=\phi(r,\Theta_r)-\phi(t,\Theta_t)
-\int_{(t,r]\times U}\mathcal L_\eta^v\phi(\iota,\Theta_\iota)\,q(d\iota,dv),
\qquad \iota\in[t,T].
\end{equation}

\begin{definition}[Relaxed control rules]
\label{def:continuous-relaxed-control}
For $\eta\in[0,\bar\eta]$, we denote $\mathcal P^{\mathrm{rel},\eta}(t,\theta)$ as the set of relaxed control rules $\bar{\mathbb P}$, which are probability measures on $(\bar{\Omega},\bar{\mathcal{F}})$ such that the state paths are continuous and the process $\{C_r^{\phi,t,\eta}\}_{r\in[t,T]}$ is a $(\bar{\mathcal F},\bar{\mathbb P})$-martingale for every $\phi\in C_b^{1,2}([0,T]\times\mathbb R^{d_\theta})$. Define the corresponding value function
\begin{equation}\label{relaxed-value}
V^{\mathrm{rel},\eta}(t,\theta):=
\inf_{\bar{\mathbb P}\in
\mathcal P^{\mathrm{rel},\eta}(t,\theta)}
\mathbb E^{\bar{\mathbb P}}\!\left[L(\Theta_T)\right].
\end{equation}
\end{definition}

Fix $\eta\in[0,\bar\eta]$ and an initial pair $(t,\theta)\in[0,T]\times\mathbb R^{d_\theta}$. Let $T$ be the training horizon. Through the natural inclusion of continuous paths into $\mathcal D^{d_\theta}$, regard the strong rules $\mathcal P_S^\eta(t,\theta)$ from \eqref{strongrules} as measures on $\bar\Omega$. Their value is $V^{\mathrm S,\eta}(t,\theta)$ as defined in \eqref{strongcontrol}. The following lemma shows that the relaxed control can still be represented as a controlled SDE. 
\begin{lemma}
\label{lem:relaxed-representation-boundedness}
Let $\bar{\mathbb P}\in\mathcal P^{\mathrm{rel},\eta}(t,\theta)$. With respect to the usual augmentation of the canonical filtration under $\bar{\mathbb P}$, the control coordinate admits a predictable $\mathcal P(U)$-valued kernel $q_r$ such that
\[q(dr,dv)=dr\,q_r(dv)\qquad \bar{\mathbb P}\text{-almost surely}.\]
Define the first two moments of the relaxed control by
\begin{equation}
\label{eq:relaxed-control-moments}
m_j(r):=\int_U v^j\,q_r(dv),\qquad j=1,2.
\end{equation}
On a filtered extension preserving the joint law of $(\Theta,q)$, there exists a $d_\theta$-dimensional Brownian motion $B$ such that, almost surely, for all $r\in[t,T]$,
\begin{equation}
\label{eq:relaxed-SDE-representation}
\Theta_r=\theta-\int_t^r m_1(s)\bar g_R(\Theta_s)\,ds+\int_t^r \sqrt{\eta m_2(s)}\,\sigma_g(\Theta_s)\,dB_s .
\end{equation}
Set $K_{R,\theta}:=\max\{R+1,|\theta|\}$. Then
\begin{equation}
\label{eq:relaxed-reachable-bound}
\sup_{t\le r\le T}|\Theta_r|\le K_{R,\theta}\qquad \bar{\mathbb P}\text{-almost surely}.
\end{equation}
The same bound holds for every strong or weak strict control rule starting from $(t,\theta)$. Under the convention $\Theta_r=\theta$ for $r<t$, the bound holds on $[0,T]$ as well.
\end{lemma}

\begin{proof}
Let $\Pi $ denote the predictable $\sigma$-field of $(\bar{\mathcal F}_r)$. For each bounded right-continuous test martingale $\mathcal M$ and $t\le a<b\le T$, by the fact that $\bar{\mathcal F}_a\subseteq\bar{\mathcal F}_{a+h}$ for $0<h<b-a$, we can derive 
\[\mathbb E^{\bar{\mathbb P}}[\mathbf 1_A \mathcal M_b]
=\lim_{h\downarrow0}\mathbb E^{\bar{\mathbb P}}[\mathbf 1_A \mathcal M_{a+h}]
=\mathbb E^{\bar{\mathbb P}}[\mathbf 1_A \mathcal M_a],\qquad A\in\mathcal F_a,\]
Fix $u_\circ\in U$. Let $I_n(r):=((r-1/n)^+,r]$ be a time interval of length $\frac{1}{n}$ with its right endpoint fixed at $r$. Then we define $Q_r^n:=nq(I_n(r),\cdot)+(1-nr)^+\delta_{u_\circ}$ as a sequence of probability measures.

For $f\in C(U)$, the adapted process $H_f(r):=\int_{[0,r]\times U}f(v)\,q(ds,dv)$ satisfies
\[
\begin{aligned}
|H_f(r)-H_f(s)|&\le\|f\|_\infty |r-s|,\\
Q_r^n(f)&=n\big[H_f(r)-H_f((r-1/n)^+)\big]+(1-nr)^+f(u_\circ).
\end{aligned}
\]
Thus $Q^n(f)$ is continuous and predictable. Choose a countable dense family $(f_k)_{k\ge1}$ in the unit ball of $C(U)$. Since $\mathcal B(\mathcal P(U))=\sigma(\mu\mapsto\mu(f_k):=\int_U f_k\,d\mu:k\ge1)$, each $Q^n$ is $\bar{\mathcal F}_r$-measurable and predictable. Set
\[\begin{aligned}
E&:=\bigcap_{k\ge1}
\big\{\liminf_n Q^n(f_k)=\limsup_n Q^n(f_k)\big\},\\
q_r&:=\begin{cases}
\underset{n\to\infty}{lim}Q_r^n,& (r,\omega)\in E,\\
\delta_{u_\circ},& (r,\omega)\notin E .
\end{cases}
\end{aligned}\]
Weak compactness of \(\mathcal P(U)\) and convergence on the separating family \(\{f_k\}\) imply \(Q_r^n\Rightarrow q_r\). Since \(E\) and each \(Q^n\) are predictable, extending \(q_r\) by \(\delta_{u_\circ}\) on \(E^c\) yields a predictable kernel. Therefore
\[
q(dr,dv)=dr\,q_r(dv)\qquad\bar{\mathbb P}\text{-almost surely}.
\]
The moments $m_j(r)=\int_U v^j\,q_r(dv)$ are predictable and satisfy $|m_1(r)|\le u_{max},0\le m_2(r)\le u_{max}^2 .$
The generator in the relaxed martingale problem is
\[
\mathcal G_s f(x)
=-m_1(s)\bar g_R(x)\cdot Df(x)
+\tfrac{\eta}{2}m_2(s)\operatorname{tr}\!\big(A_R(x)D^2f(x)\big).
\]
Set $K:=\max\{R+1,|\theta|\}$ and choose $\psi\in C_c^\infty(\mathbb R^{d_\theta};[0,1])$ with $\{\psi=1\}=\overline B_K$. Since $D\psi=D^2\psi=0$ on $\overline B_K$ and both $\bar g_R$ and $A_R$ vanish outside $\overline B_K$, we have $\mathcal L_\eta^v\psi=0$ for every $v\in U$. Thus $\psi(\Theta)$ is a martingale under every relaxed rule by the martingale problem, and under every strong or weak strict rule by It\^{o}'s formula. This right-continuous martingale is bounded above by its initial value $\psi(\theta)=1$, so it is indistinguishable from $1$. Hence
\[\sup_{t\le r\le T}|\Theta_r|\le K\qquad\text{almost surely},\]
which proves \eqref{eq:relaxed-reachable-bound}.
Choose $\chi\in C_c^\infty(\mathbb R^{d_\theta})$ with $\chi\equiv1$ on $B_{K+1}$. For every polynomial $p$,
\[\chi p\in C_c^\infty(\mathbb R^{d_\theta}),\qquad
D^\alpha(\chi p)(\theta)=D^\alpha p(\theta)\quad (|\theta|\le K,\ |\alpha|\le2).\]
Consequently, almost surely for all $s\in[t,T]$, $(\chi p)(\Theta_s)=p(\Theta_s)$ and $\mathcal G_s(\chi p)(\Theta_s)=\mathcal G_s p(\Theta_s)$.

By Definition~\ref{def:continuous-relaxed-control}, $\Theta$ has continuous paths almost surely. Testing with $\chi x_i$ and using \eqref{eq:relaxed-reachable-bound}, we obtain
\[
N_r:=\Theta_r-\theta+\int_t^r m_1(s)\bar g_R(\Theta_s)\,ds,
\qquad N_r^i=C_r^{\chi x_i}.
\]
Thus $N$ is a continuous martingale with $N_t=0$. Testing with $\chi x_ix_j$ and applying the product formula to $\Theta^i\Theta^j$ gives
\[\langle N^i,N^j\rangle_r-\eta\int_t^r m_2(s)A_R^{ij}(\Theta_s)\,ds =
 C_r^{\chi x_ix_j} -\int_t^r\bigl(\Theta_s^i\,dN_s^j+\Theta_s^j\,dN_s^i\bigr).\]
The right-hand side is a continuous local martingale. The left-hand side has finite variation and starts from zero, so it vanishes identically. Hence $d\langle N\rangle_s=\eta m_2(s)A_R(\Theta_s)\,ds.$

The integral representation theorem (\cite{Kallenberg1997}, Theorem 16.12) guarantees the existence of a \(d_\theta\)-dimensional Brownian motion $B$ on a filtered extension preserving the joint law of \((\Theta,q)\), such that\[N_r=\int_t^r\sqrt{\eta m_2(s)}\,\sigma_g(\Theta_s)\,dB_s.\]
Substitution into the definition of $N$ gives \eqref{eq:relaxed-SDE-representation}.
\end{proof}

The following lemma shows that for any relaxed control rule $\bar{\mathbb P}$, one can find a strong control $u^{\varepsilon}$ that is piecewise constant on a finite deterministic time grid. Moreover, its cost is at most $\varepsilon$ higher than that of the relaxed control.

\begin{lemma}
\label{lem:strict-control-value-approximation}
For every $\bar{\mathbb P}\in\mathcal P^{\mathrm{rel},\eta}(t,\theta)$ and $\varepsilon>0$, there exists $u^\varepsilon\in\mathcal U_t$ which is piecewise constant on a finite deterministic partition of $[t,T]$, such that
\[
\widetilde{\mathbb E}\!\left[L\bigl(\Theta_T^{t,\theta;u^\varepsilon}\bigr)\right]
\le \mathbb E^{\bar{\mathbb P}}[L(\Theta_T)]+\varepsilon .
\]
\end{lemma}

\begin{proof}
If $t=T$, both costs equal $L(\theta)$. Suppose $t<T$ and write $\tilde{T}=T-t$. On the shifted horizon, define
\[F=\{\omega\in C([0,\infty),\mathbb R^{d_\theta}):\omega(\tilde{T})\in \overline B_{K_{R,\theta}}\},
\qquad\Phi_1(\omega)=
\begin{cases}
-L(\omega(\tilde{T})), & \omega\in F,\\0,  & \omega\notin F .
\end{cases}\]
Since $L$ is continuous and nonnegative, $\Phi_1$ is lower semicontinuous. By Lemma~\ref{lem:relaxed-representation-boundedness}, every admissible diffusion has terminal state in $\overline B_{K_{R,\theta}}$ almost surely. Therefore, $\mathbb{E}[\Phi_1]=-\mathbb{E}[L(\omega(\tilde{T}))]$. Applying \cite[Theorem~4.10(ii)]{ElKarouiTan2024} to the control problem with terminal reward $\Phi_1$ yields
\[
\inf_{u\in\mathcal U_t}J(t,\theta;u)=V^{\mathrm{rel},\eta}(t,\theta).
\]
Choose $u\in\mathcal U_t$ with $J(u)\le V^{\mathrm{rel},\eta}(t,\theta)+\varepsilon/2$. Let $h=\tilde{T}/n$ and $t'_k=t+kh$. Set $u^n=u_\circ$ on $[t,t'_1]$ and
\[u^n_r=\frac1h\int_{t'_{k-1}}^{t'_k}u_\iota\,d\iota,\qquad r\in(t'_k,t'_{k+1}],\quad 1\le k<n.\]
Each average is measurable at $t'_k$ and belongs to the interval $U$. By one-sided Lebesgue differentiation and boundedness of $U$, $\widetilde{\mathbb E}\int_t^T|u^n_s-u_s|^2\,ds\to0$. The SDE stability estimate on the same Brownian space gives
\[\widetilde{\mathbb E}|\Theta_T^{t,\theta;u^n}-\Theta_T^{t,\theta;u}|^2
\le C\,\widetilde{\mathbb E}\int_t^T|u^n_s-u_s|^2\,ds\longrightarrow0 .\]
Both terminal states lie in $\overline B_{K_{R,\theta}}$, where $L$ is bounded and uniformly continuous. Thus $J(u^n)\to J(u)$. For $n$ large enough, $u^\varepsilon=u^n$ is constant on each interval of the deterministic partition and satisfies
\[J(t,\theta;u^\varepsilon)\le J(t,\theta;u)+\varepsilon/2
\le V^{\mathrm{rel},\eta}(t,\theta)+\varepsilon
\le \mathbb E^{\bar{\mathbb P}}[L(\Theta_T)]+\varepsilon .\]
\end{proof}

\begin{proposition}[Equality of continuous-time control values]
\label{value-equi}
Under the standing assumptions, for every $\eta\in[0,\bar\eta]$ and $(t,\theta)\in[0,T]\times\mathbb R^{d_\theta}$, $V^{\mathrm S,\eta}(t,\theta)=V^{\mathrm{rel},\eta}(t,\theta)=:V^\eta(t,\theta).$
\end{proposition}

\begin{proof}
For $u\in\mathcal U_t$, set $q^u(dr,dv)=dr\,\delta_{u_r}(dv)$ on $[t,T]$. Let $\bar{\mathbb P}^{u}:=\widetilde{\mathbb P}\circ(\Theta^{t,\theta;u},q^u)^{-1}.$ The state process has continuous paths, and It\^{o}'s formula gives the martingale property in Definition~\ref{def:continuous-relaxed-control}. Hence $\bar{\mathbb P}^{u}\in\mathcal P^{\mathrm{rel},\eta}(t,\theta)$. Since $\mathbb E^{\bar{\mathbb P}^{u}}[L(\Theta_T)]=\widetilde{\mathbb E}[L(\Theta_T^{t,\theta;u})],$ taking the infimum over $u\in\mathcal U_t$ yields
\begin{equation}
\label{eq:continuous-value-inclusion-inequalities}
V^{\mathrm{rel},\eta}(t,\theta)\le V^{\mathrm S,\eta}(t,\theta).
\end{equation}
Conversely, fix $\bar{\mathbb P}\in\mathcal P^{\mathrm{rel},\eta}(t,\theta)$ and $\varepsilon>0$. By Lemma~\ref{lem:strict-control-value-approximation}, there exists $u^\varepsilon\in\mathcal U_t$ such that
\[
V^{\mathrm S,\eta}(t,\theta)
\le \widetilde{\mathbb E}[L(\Theta_T^{t,\theta;u^\varepsilon})]
\le \mathbb E^{\bar{\mathbb P}}[L(\Theta_T)]+\varepsilon.
\]
Taking the infimum over $\bar{\mathbb P}$ and letting $\varepsilon\downarrow0$ gives
\begin{equation}
\label{eq:reverse-continuous-value-inequalities}
V^{\mathrm S,\eta}(t,\theta)\le V^{\mathrm{rel},\eta}(t,\theta).
\end{equation}
\end{proof}

\subsection{The auxiliary discrete problem and its compactness}
In the following section, we introduce \(\delta\) as the time-discretization step size to transform the continuous-time stochastic control problem into an auxiliary discrete recursive problem for approximating the continuous dynamics. The parameter \(\delta\) controls the temporal grid resolution of the Euler discretization, while \(\eta\) separately tunes the magnitude of the random perturbation introduced by mini-batch sampling.

Fix $\eta\in[0,\bar\eta]$ and $(t,\theta)\in[0,T)\times\mathbb R^{d_\theta}$. Let $\delta>0$ satisfy $K_{\delta}:=\frac{T-t}{\delta}\in\mathbb N.$ In this way, the grid points become
\[t_k^{\delta}=t+k\delta,\quad k=0,\cdots,K_{\delta},\quad \mathbb{T}_{\delta}:=\{t_0^{\delta},\cdots,t_{K_{\delta}}^{\delta}\}\]
On a filtered probability space $(\Omega^{\delta},\mathcal F^{\delta},\mathbb P^{\delta})$, let $\{\zeta_k^M:k=1,\cdots,K_{\delta}\}$ be adapted mini-batch with the prescribed sampling law, with $\zeta_{k+1}^M$ independent of $\mathcal F_k$. Define
\[\mathcal U^{\delta,\eta}:=\left\{
u=(u_k)_{k=0}^{K_{\delta}-1}:
u_k\text{ is $U$-valued and $\mathcal F_k$-measurable}
\right\}.\]
Define the increment where $\xi_R$ is define in \eqref{centered-noise}
\begin{equation}
\label{eq:auxiliary-one-step-increment}
h_{\delta,\eta}(t,\theta,u,\zeta):=-\delta u\bar g_R(\theta)
-\sqrt{\delta\eta}\,u\xi_R(\theta;\zeta).
\end{equation}
By construction, on the diagonal $\delta=\eta>0$ we have $h_{\eta,\eta}(t,\theta,u,\zeta)=-\eta uG_R(\theta;\zeta)$. For $u\in\mathcal U^{\delta,\eta}$, define the state by
\begin{equation}
\label{auxiliary-discrete-process}
\theta_0^{\delta,\eta}=\theta,
\quad\theta_{k+1}^{\delta,\eta}=\theta_k^{\delta,\eta}+h_{\delta,\eta}
\bigl(t_k^{\delta},\theta_k^{\delta,\eta},u_k,\zeta_{k+1}^M\bigr),
\quad k=0,\ldots,K_{\delta}-1.
\end{equation}
Its piecewise constant interpolation and control are
\[\widehat\theta_r^{\delta,\eta}:=\theta_k^{\delta,\eta},
\quad u_r^{\delta,\eta}:=u_k,
\qquad r\in[t+k\delta,t+(k+1)\delta).\]
Set $\widehat\theta_T^{\delta,\eta} :=\theta_{K_{\delta}}^{\delta,\eta}$ and $u_T^{\delta,\eta}:=u_\circ$. Before $t$, extend the state by $\theta$ and the control by $u_\circ$. The induced control rules and their set are defined by
\[\bar{\mathbb P}^{\delta}:=\mathbb P^{\delta}\circ
\bigl(\widehat\theta^{\delta,\eta},
q^{u^{\delta,\eta}}\bigr)^{-1},
\qquad
\mathcal P^{\delta}(t,\theta):=\left\{\bar{\mathbb P}^{\delta}:u\in\mathcal U_t^{\delta,\eta}\right\}.\]
The corresponding value function is
\begin{equation}
\label{auxiliary-discrete-value}
V^{\delta,\eta}(t,\theta):=\inf_{\bar{\mathbb P}^{\delta}\in\mathcal P^{\delta}(t,\theta)}\mathbb E^{\bar{\mathbb P}^{\delta}}\!\left[
L\bigl(\theta_{K_{\delta}}^{\delta,\eta}\bigr)\right].
\end{equation}
For $\phi\in C_b^{1,2}
([0,T]\times\mathbb R^{d_\theta})$, define the discrete generator by
\begin{equation}
\label{eq:auxiliary-discrete-generator}
\mathcal L_{\delta,\eta}^u\phi(t,\theta):=\frac1\delta
\mathbb E\!\left[\phi\bigl(t+\delta,\theta+h_{\delta,\eta}(t,\theta,u,\zeta)\bigr)-\phi(t,\theta)\right]
\end{equation}
Recall the continuous generator\eqref{generator}
\begin{equation}
\label{eq:continuous-generator-recall}
\mathcal L_\eta^u\phi(t,\theta)=\partial_t\phi(t,\theta)-u\bar g_R(\theta)\cdot D_\theta\phi(t,\theta)+\frac{\eta u^2}{2}\operatorname{Tr}\!\left[A_R(\theta)D_\theta^2\phi(t,\theta)\right].
\end{equation}
The following lemma establishes a uniform consistency estimate for $\mathcal L_{\delta,\eta}^u$ and $\mathcal L_\eta^u$.

\begin{lemma}
\label{localconsistency}
For every $\phi\in C_b^\infty([0,T]\times\mathbb R^{d_\theta})$ and $0\le t \le T-\delta$, there exists a constant $C_\phi<\infty$ such that
\[\left|\mathcal L_{\delta,\eta}^u\phi(t,\theta)
-\mathcal L_\eta^u\phi(t,\theta)\right|\leq C_\phi\sqrt\delta\]
for all $0<\delta\leq\min\{1,T\}$, $\eta\in[0,\bar\eta]$ and $(\theta,u)\in\mathbb R^{d_\theta}\times U$.
\end{lemma}

\begin{proof}
From the assumptions $\mathbb E[\xi_R]=0$ and $\mathbb E[\xi_R\xi_R^\top]=A_R(\theta)$, we compute
\[\mathbb E[h_{\delta,\eta}(t,\theta,u,\zeta)]=-\delta u\bar g_R(\theta),
\qquad\mathbb E[h_{\delta,\eta}h_{\delta,\eta}(t,\theta,u,\zeta)^\top]=\delta^2u^2\bar g_R(\theta)\bar g_R(\theta)^\top+\delta\eta u^2A_R(\theta).\]
Localized moment bounds yield a constant $C<\infty$, independent of $\delta,\eta,\theta,u$ such that
\[\mathbb E|h_{\delta,\eta}(t,\theta,u,\zeta)|^2\leq C\delta,
\qquad\mathbb E|h_{\delta,\eta}(t,\theta,u,\zeta)|^3\leq C\delta^{3/2}.\]
Taylor's formula at $(t,\theta)$, combined with the boundedness of $\bar g_R$ and the smoothness of $\phi\in C_b^\infty$, gives the error decomposition for the generator difference:
\[\left|\mathcal L_{\delta,\eta}^u\phi(t,\theta)-\mathcal L_\eta^u\phi(t,\theta)\right|\leq C_\phi\left(\delta+\mathbb E|h_{\delta,\eta}(t,\theta,u,\zeta)|+\frac{\mathbb E|h_{\delta,\eta}(t,\theta,u,\zeta)|^3}{\delta}\right).\]
Since $\mathbb E|h_{\delta,\eta}(t,\theta,u,\zeta)|=O(\sqrt{\delta})$, $\mathbb E|h_{\delta,\eta}(t,\theta,u,\zeta)|^3/\delta=O(\sqrt{\delta})$, and $\delta\le\sqrt{\delta}$ for $\delta\in(0,1]$, applying Cauchy-Schwarz inequality we obtain
\[C_\phi\left(\delta+\mathbb E|h_{\delta,\eta}(t,\theta,u,\zeta)|+\frac{\mathbb E|h_{\delta,\eta}(t,\theta,u,\zeta)|^3}{\delta}\right)\leq C_\phi\sqrt\delta\]
\end{proof}

The next estimates yield tightness of the joint rules, continuity of the limiting state paths and uniform integrability of the terminal costs. 

\begin{lemma}
\label{tightness}
Let $\delta_n\downarrow0$, $\eta_n\in[0,\bar\eta]$, and $(t_n,\theta_n)\to(t,\theta)$ on admissible grids. Let $\theta_k:=\theta_k^{\delta,\eta}$. For any $\bar{\mathbb P}_n\in
\mathcal P^{\delta_n}(t_n,\theta_n)$ and every finite $p\geq2$,
\begin{equation}
\label{eq:discrete-uniform-moments}
\sup_n\mathbb E^{\bar{\mathbb P}_n}\!\left[\sup_{0\leq k\leq K_{\delta}}|\theta_k|^p\right]<\infty.
\end{equation}
The joint laws are tight on $\bar\Omega$, their state marginals are $C$-tight, and
\begin{equation}
\label{eq:discrete-terminal-ui}
\sup_n\mathbb E^{\bar{\mathbb P}_n}\!\left[|L(\theta_{K_{\eta}})|^2\right]<\infty.
\end{equation}
\end{lemma}

\begin{proof}
For each $n$, work on a probability space realizing $\bar{\mathbb P}_n$. Define
\[
D_k:=-\sum_{j<k}\delta u_j\bar g_R(\theta_j),
\qquad
M_k:=-\sum_{j<k}\sqrt{\delta\eta}\,u_j
\xi_R(\theta_j;\zeta_{j+1}^M),
\]
so that $\theta_k=\theta_0+D_k+M_k$. Let $\Delta M_j:=M_{j+1}-M_j$. The localized moment bounds and independence of the fresh mini-batches give
\[\mathbb E^{\bar{\mathbb P}_n}[\Delta M_j\mid\mathcal F_j]=0,
\quad\mathbb E^{\bar{\mathbb P}_n}[|\Delta M_j|^2\mid\mathcal F_j]\leq C\delta_n,\quad\mathbb E^{\bar{\mathbb P}_n}[|\Delta M_j|^p\mid\mathcal F_j]\leq C_p\delta_n^{p/2},\]
with constants independent of $n$ and the controls. Moreover, the total variation of $D$ is at most $CT$. The martingale maximal inequality yields
\begin{align*}
&\mathbb E^{\bar{\mathbb P}_n}[\max_{k\leq K_\delta}|M_k|^p]\\
&\leq C_p\mathbb E^{\bar{\mathbb P}_n}\!\left[\left(\sum_{j<K_\delta}\mathbb E^{\bar{\mathbb P}_n}[|\Delta M_j|^2\mid\mathcal F_j]\right)^{p/2}\right]+C_p\sum_{j<K_\delta}\mathbb E^{\bar{\mathbb P}_n}|\Delta M_j|^p\\
&\leq C_p\left(T^{p/2}+T\delta_n^{p/2-1}\right).
\end{align*}
By the boundness of $\delta_n$ we complete the proof of \eqref{eq:discrete-uniform-moments}. For $\delta\leq1$, the third-moment bound on $h_{\delta,\eta}$ gives for every $\varepsilon>0$,
\begin{equation}
\label{eq:vanishing-largest-jump}
\mathbb P(\underset{0<r\leq T}{sup}\left|\widehat\theta_r^{\delta,\eta}-\widehat\theta_{r-}^{\delta,\eta}\right|>\varepsilon)\leq\varepsilon^{-3}
\sum_{j<K_\delta}\mathbb E\!\left[|h_{\delta,\eta}(t_j,\theta_j,u_j,\hat{\xi}_{j+1})|^3\right]\leq C\varepsilon^{-3}T\sqrt\delta.
\end{equation}
Fix $h>0$ and stopping times $0\leq\tau\leq\sigma\leq(\tau+h)\wedge T$ for the natural filtration of $\widehat\theta^{\delta,\eta}$. Define the rounded grid indices by
\[K_{\tau}:=\min\{k\in\{0,\ldots,K_{\delta}\}:t+k\delta\geq\tau\},
\quad K_{\sigma}:=\min\{k\in\{0,\ldots,K_{\delta}\}:t+k\delta\geq\sigma\}.\]
These are bounded $(\mathcal F_k^{\delta})$-stopping indices and $(K_{\sigma}-K_{\tau})\delta\leq h+\delta$. The conditional second-moment estimate gives
\[\mathbb E|M_{K_{\sigma}}-M_{K_{\tau}}|^2\leq C\delta\,\mathbb E[K_{\sigma}-K_{\tau}]
\leq C(h+\delta),\qquad|D_{K_{\sigma}}-D_{K_{\tau}}|\leq C(h+\delta).
\]
Since $\left|\widehat\theta_\sigma^{\delta,\eta}-\widehat\theta_\tau^{\delta,\eta}\right|\leq |\theta_{K_{\sigma}}-\theta_{K_{\tau}}|+2\underset{0<r\leq T}{sup}\left|\widehat\theta_r^{\delta,\eta}-\widehat\theta_{r-}^{\delta,\eta}\right|,$ markov's inequality and \eqref{eq:vanishing-largest-jump} imply
\[\mathbb P\!\left(\left|\widehat\theta_\sigma^{\delta,\eta}
-\widehat\theta_\tau^{\delta,\eta}\right|>\varepsilon\right)
\leq C\varepsilon^{-2}\left(h+\delta+(h+\delta)^2\right)
+C\varepsilon^{-3}T\sqrt\delta.\]
This bound is uniform over the stopping times. Letting $n\to\infty$ and then $h\downarrow0$ verifies Aldous' condition. Together with the compact containment implied by \eqref{eq:discrete-uniform-moments}, it proves tightness of the state laws. By \eqref{eq:vanishing-largest-jump}, their largest jumps converge to zero in probability, so every weak limit has continuous paths. Thus the state laws are tight. Compactness of $Q$ then gives tightness of the joint laws on $\bar\Omega$. Finally, Lemma~\ref{lem:loss-growth-ui} gives $|L(x)|^2\leq C(1+|x|^{2\widetilde r}).$ Applying \eqref{eq:discrete-uniform-moments} with $p=\max\{2,2\widetilde r\}$ proves \eqref{eq:discrete-terminal-ui}.
\end{proof}
\begin{remark} Tightness of the joint laws ensures existence of weakly convergent subsequences by Prokhorov’s theorem. The $C$-tightness of state marginals is a stronger condition: it restricts all weak limits to continuous paths in $C([0,T];\mathbb R^{d_\theta})$. 
\end{remark}

The tightness of the discrete joint rules has been established. Next, we combine this property with uniform local consistency to identify every weak limit as an admissible relaxed solution of the continuous controlled martingale problem.
\begin{lemma}
\label{distocont}
Let $\delta_n\downarrow0$, $\eta_n\in[0,\bar\eta]$ with $\eta_n\to\eta_*$, and $(t_n,\theta_n)\to(t,\theta)$ on admissible grids. If $\bar{\mathbb P}_n\in
\mathcal P^{\delta_n}(t_n,\theta_n)$ and $\bar{\mathbb P}_n\Rightarrow\bar{\mathbb P}$, then $\bar{\mathbb P}\in\mathcal P^{\mathrm{rel},\eta_*}(t,\theta).$
\end{lemma}

\begin{proof}
By Lemma~\ref{tightness}, the state paths are continuous $\bar{\mathbb P}$-almost surely.  For $t<T$, fix $t<r<\iota\leq T$ and $\phi\in C_b^\infty([0,T]\times\mathbb R^{d_\theta})$. Set the time grid starting from $t_n$ as $\{t_k^n:=t_n+k\delta_n; k=0,\ldots,K_{\delta_n}\}$.  For $r\in[t_n,T]$, define grid values corresponding to continuous time
\[k_n(r):=\max\{k\in\{0,\ldots,K_{\delta_n}\}:t_k^n\leq r\},\qquad\]
Let \((\Omega_n,\{\mathcal F_k^n\}_{k\ge0},\mathcal F^n,\mathbb P_n)\) be the filtered probability space supporting the discrete trajectories and controls, and \(\bar{\mathbb P}_n\) the associated pushforward measure on \(\bar\Omega\). Denote the grid states and controls by $\theta_k^n$ and $u_k^n$. Independence of the fresh mini-batches implies that
\[M_j^{n,\phi}:=\phi(t_j^n,\theta_j^n)-\phi(t_n,\theta_n)-\sum_{k=0}^{j-1}
\delta_n\mathcal L_{\delta_n,\eta_n}^{u_k^n}\phi(t_k^n,\theta_k^n),\qquad j=0,\ldots,K_{\delta_n}(t_n),\]
is a discrete martingale.

Let $\ell,m\geq1$, $\rho_i,a_j\in[0,r]$, $f_j\in C([0,T]\times U)$, and $F\in C_b(\mathbb R^{\ell d_\theta+m};\mathbb{R})$. Define the history cylinder $\Psi:\bar{\Omega}\to\mathbb{R}$
\begin{equation}
\label{eq:history-cylinder}
\Psi(\omega,q):=F\left(\omega_{\rho_1},\ldots,\omega_{\rho_\ell},\int_{[0,a_1]\times U}f_1(a,v)\,q(da,dv),\ldots,\int_{[0,a_m]\times U}f_m(a,v)\,q(da,dv)\right).
\end{equation}
For $\omega_n\in\Omega_n$, let $\Phi_n:\Omega_n\to\Omega$ be the map that $\Phi_n(\omega_n)=(\omega,q)\in\Omega$. For sufficiently large $n$, we have $t_n<r$. The pullback $\Psi\circ\Phi_n$ is $\mathcal F_{k_n(r)}^n$-measurable on $\Omega_n$, as the state and control on the grid interval containing $r$ are known at its left endpoint. Writing $\mathbb E$ for expectation under $\mathbb P_n$, 
\[ \mathbb E\!\left[ (\Psi\circ\Phi_n)\cdot \big(M_{k_n(\iota)}^{n,\phi}-M_{k_n(r)}^{n,\phi}\big) \right]=0. \]
Lemma~\ref{localconsistency} and the bounded time derivatives of $\phi$ give, for all sufficiently large $n$,
\[\left|\delta_n\mathcal L_{\delta_n,\eta_n}^{u_k^n}
\phi(t_k^n,\theta_k^n)-\int_{t_k^n}^{t_{k+1}^n}
\mathcal L_{\eta_n}^{u_k^n}\phi(r,\theta_k^n)\,dr\right|
\leq C_\phi\delta_n^{3/2}.\]
Summing over complete grid intervals gives an error bounded by $C_\phi\sqrt{\delta_n}$. The boundary intervals contribute $O(\delta_n)$, and replacing $\eta_n$ by $\eta_*$ contributes $O(|\eta_n-\eta_*|)$. Moreover, the state interpolation is constant between grid points, so rounding the endpoint evaluations also contributes $O(\delta_n)$.

Recall $C^{\phi,t,\eta_*}$ defined in \eqref{martingale-process}. Combining the preceding estimates with the discrete martingale identity yields
\begin{equation}
\label{approximate-martingale}
\left|\mathbb E^{\bar{\mathbb P}_n}\!\left[\Psi\left(C_\iota^{\phi,t,\eta_*}
  -C_r^{\phi,t,\eta_*}\right)\right]\right|\leq C_{\phi}
\left(\sqrt{\delta_n}+|\eta_n-\eta_*|\right).
\end{equation}
For continuous state paths, $J_1$ convergence implies uniform convergence. Together with continuity of the coefficients we have $(\omega,q)\longmapsto\Psi(\omega,q)\left(C_\iota^{\phi,t,\eta_*}(\omega,q)-C_r^{\phi,t,\eta_*}(\omega,q)\right)$ is continuous at every pair with continuous state path. This functional is bounded, since $\phi$ and $\mathcal L_{\eta_*}^v\phi$ are bounded. Weak convergence and \eqref{approximate-martingale} therefore give
\[\mathbb E^{\bar{\mathbb P}}\!\left[\Psi\left(C_\iota^{\phi,t,\eta_*}
-C_r^{\phi,t,\eta_*}\right)\right]=0.\]
The cylinder functionals \eqref{eq:history-cylinder} generate the $\sigma$-algebra $\bar{\mathcal F}_r$. A monotone class argument extends the martingale identity to all bounded $\bar{\mathcal F}_r$-measurable $\Psi$. By dominated convergence as $r\downarrow t$, $C^{\phi,t,\eta_*}$ is a martingale for all $\phi\in C_b^\infty$. Bounded coefficients and $q([0,T]\times U)=T$ allow dominated convergence to extend the martingale property to $\phi\in C_b^{1,2}$. Combined with pre-start conditions and continuity of state paths, we obtain $\bar{\mathbb P}\in\mathcal P^{\mathrm{rel},\eta_*}(t,\theta)$.
\end{proof}

\subsection{Discrete approximation of step-feedback controls}
Fix $\eta\in[0,\bar\eta]$ and $(t,\theta)\in[0,T)\times\mathbb R^{d_\theta}$. Work on the fixed Brownian probability space $(\widetilde\Omega,\widetilde{\mathcal F},
\widetilde{\mathbb F}^{\,t},\widetilde{\mathbb P})$ used in the strong formulation. For each $k=0,\ldots,K_\delta-1$, let $w_k:(\mathbb R^{d_\theta})^{k+1}\to U$ be Lipschitz. Consider the localized SME \eqref{eq:localized-SME} under the step-feedback control
\begin{equation}
\label{lipschitz-control}
u_r^\delta:=w_k\!\left(\Theta_{t_0}^{t,\theta;u^\delta},\ldots,\Theta_{t_k}^{t,\theta;u^\delta}\right),\qquad r\in[t_k,t_{k+1}),\quad k=0,\ldots,K_\delta-1.
\end{equation}
At each grid time $t_k$, the action $w_k\bigl(\Theta_{t_0}^{t,\theta;u^\delta},\ldots,\Theta_{t_k}^{t,\theta;u^\delta}\bigr)$ is $\widetilde{\mathcal F}_{t_k}$-measurable and is held fixed on $[t_k,t_{k+1})$. Since the localized coefficients are bounded and globally Lipschitz in the state uniformly over $U$, the SDE has a unique strong solution on each successive interval. This recursion defines the state on $[t,T]$ and yields a progressively measurable control $u^\delta\in\mathcal U_t$.

Extend the state by $\theta$ and the control by $u_\circ$ before the initial time $t$. Define
\[q^{u^\delta}(dr,dv):=dr\,\delta_{u_r^\delta}(dv),\qquad\bar{\mathbb P}:=\widetilde{\mathbb P}\circ\bigl(\Theta^{t,\theta;u^\delta},q^{u^\delta}\bigr)^{-1}.\]
Let $\mathcal P_S^{\mathrm{sd},\eta}(t,\theta)$ denote the collection of joint laws of the localized state process and its associated control measure induced by controls of the form \eqref{lipschitz-control}:
\[\mathcal P_S^{\mathrm{sd},\eta}(t,\theta):=\left\{\widetilde{\mathbb P}\circ
\bigl(\Theta^{t,\theta;u^\delta},q^{u^\delta}\bigr)^{-1}\;\middle|\;
u^{\delta}=(u_r^\delta)_{r\in[0,T]}\right\}.\]
Define the value function with the the canonical state process on $\bar\Omega$:
\[V_S^{\mathrm{sd},\eta}(t,\theta):=
\inf_{\bar{\mathbb P}\in\mathcal P_S^{\mathrm{sd},\eta}(t,\theta)}
\mathbb E^{\bar{\mathbb P}}\!\left[L(\Theta_T)\right],\]
The following lemma shows that, for each fixed mesh $\delta$ and fixed feedback maps $w_0,\ldots,w_{K_\delta-1}$, the induced rule can be recovered on auxiliary grids of mesh $\delta_n\downarrow0$. Both the joint laws and the expected terminal costs converge as the initial data and the noise parameter approach their target values.

\begin{lemma}
\label{lem:moving-sd-recovery}
Under the standing assumptions for the fixed localized model, let $\delta_n\downarrow0$, $\eta_n\to\eta_*$ in $[0,\bar\eta]$, and $(t_n,\theta_n)\to(t,\theta)$ on admissible grids. For every $\bar{\mathbb P}\in\mathcal P_S^{\mathrm{sd},\eta_*}(t,\theta)$, there exist $\bar{\mathbb P}_n\in \mathcal P^{\delta_n,\eta_n}(t_n,\theta_n)$ such that
\begin{equation}
\label{eq:moving-recovery-full-convergence}
\bar{\mathbb P}_n\Rightarrow\bar{\mathbb P},
\qquad
\mathbb E^{\bar{\mathbb P}_n}[L(\Theta_T)]
\longrightarrow
\mathbb E^{\bar{\mathbb P}}[L(\Theta_T)].
\end{equation}
\end{lemma}
\begin{proof}
If $t=T$, take $u^n\equiv u_\circ$. For $t<T$, fix an admissible mesh $\delta$ and Lipschitz maps $w_0,\ldots,w_{K_\delta-1}$ whose step-feedback control \eqref{lipschitz-control} induces $\bar{\mathbb P}$. On the auxiliary grid $t_j^n=t_n+j\delta_n$,  for $r\in[t_j^n,t_{j+1}^n)$ 
\[u_r^n:=\begin{cases}u_\circ,
& t_j^n<t,\\[2pt]
w_k\!\left(\widehat\theta_{t_0}^{\,n},\ldots,\widehat\theta_{t_k}^{\,n}\right),
& t_j^n\in[t_k,t_{k+1}),\quad k=0,\ldots,K_\delta-1.\end{cases}\]
Each action depends only on states observed by $t_j^n$, so the induced laws $\bar{\mathbb P}_n$ are admissible.

By Lemma~\ref{tightness} and~\ref{distocont}, these laws are tight and every weak limit is relaxed admissible with continuous state paths. For $t=T$, the prescribed extensions uniquely determine the limit as $\bar{\mathbb P}$. For $t<T$, take a joint Skorokhod representation along any weakly convergent subsequence. Since the limiting state paths are continuous,
\[\sup_{0\le r\le T}\bigl|\widehat\theta_r^{\,n}-\Theta_r\bigr|
\longrightarrow0,\qquad q^{u^n}\longrightarrow q.\]
Fix $k\in\{0,\ldots,K_\delta-1\}$ and $r\in(t_k,t_{k+1})$. For all sufficiently large $n$, the auxiliary interval containing $r$ satisfies $t_k<t_j^n\le r<t_{k+1},$ and continuity of $w_k$ yields
\[
u_r^n
=
w_k\!\left(
\widehat\theta_{t_0}^{\,n},\ldots,
\widehat\theta_{t_k}^{\,n}
\right)
\longrightarrow
w_k(\Theta_{t_0},\ldots,\Theta_{t_k})
\qquad\text{almost surely}.
\]
The exceptional decision times form a finite set. Thus, for every $\varphi\in C([0,T]\times U)$, boundedness of $\varphi$ and dominated convergence theorem give
\begin{align*}
\int_{[0,T]\times U}\varphi(r,v)\,q(dr,dv)
&=\lim_{n\to\infty}\int_{[0,T]\times U}\varphi(r,v)\,q^{u^n}(dr,dv)\\
&=\int_0^t\varphi(r,u_\circ)\,dr+
\sum_{k=0}^{K_\delta-1}\int_{t_k}^{t_{k+1}}
\varphi\!\left(r,w_k(\Theta_{t_0},\ldots,\Theta_{t_k})\right)\,dr.
\end{align*}
Since continuous test functions determine finite Borel measures on $[0,T]\times U$, we obtain
\begin{equation}
\label{eq:moving-recovery-map-convergence}
q(dr,dv)=
\begin{cases}
dr\,\delta_{u_\circ}(dv),& 0\le r<t,\\[2pt]
dr\,\delta_{w_k(\Theta_{t_0},\ldots,\Theta_{t_k})}(dv),& r\in[t_k,t_{k+1}),
\quad k=0,\ldots,K_\delta-1,
\end{cases}
\qquad\text{almost surely}.
\end{equation}
The limiting rule and $\bar{\mathbb P}$ have the same initial state and use the same step-feedback maps by \eqref{eq:moving-recovery-map-convergence}. Thus, the joint law of $(\Theta,q)$ is $\bar{\mathbb P}$ and every subsequential weak limit equals $\bar{\mathbb P}$. Since $(\bar{\mathbb P}_n)_{n\ge1}$ is tight, it follows that $\bar{\mathbb P}_n\Rightarrow\bar{\mathbb P}$.

Finally, continuity of terminal evaluation at continuous paths and continuity of $L$ give convergence in distribution of the terminal costs. Uniform integrability from \eqref{eq:discrete-terminal-ui} then yields the convergence of expectations in \eqref{eq:moving-recovery-full-convergence}.
\end{proof}
The preceding lemma recovers each fixed strictly discrete step control from the auxiliary discrete models. To turn this control-level result into a value comparison, we next show that bounded Lipschitz Markov-step controls are value dense in the continuous strong class. It also shows that restricting the strong control problem to strictly discrete step controls with bounded Lipschitz feedbacks does not change its value. 


\begin{lemma}
\label{lem:lipschitz-markov-step-density}
 Fix $\eta\in[0,\bar\eta]$, $(t,\theta)\in[0,T]\times\mathbb R^{d_\theta}$, and $\varepsilon>0$. There exists a step-feedback control $u^\delta$ from the preceding class such that
\[
J(t,\theta;u^\delta)
\leq V^{\mathrm S,\eta}(t,\theta)+\varepsilon.
\]
For $t<T$, the feedback on each interval $[t_k,t_{k+1})$ can be chosen as a Lipschitz function of the current state $\Theta_{t_k}$ alone. Consequently,
\begin{equation}
\label{sd-value}
V_S^{\mathrm{sd},\eta}(t,\theta)
=V^{\mathrm S,\eta}(t,\theta)
=V^{\mathrm{rel},\eta}(t,\theta)
=V^\eta(t,\theta).
\end{equation}
\end{lemma}

\begin{proof}
At $t=T$, the claim follows from the prescribed terminal rule. Fix $t<T$ and set $K:=\overline B_{K_{R,\theta}}$. By Lemma~\ref{lem:strict-control-value-approximation} and Proposition~\ref{value-equi}, choose a uniform grid $\pi=\{t_k=t+k\delta:k=0,\ldots,K_\delta\}$ such that
\begin{equation}
\label{eq:lipschitz-markov-uniform-grid-density}
\inf_{u\in\mathcal U_t(\pi)}J(t,\theta;u)
\le V^{\mathrm S,\eta}(t,\theta)+\frac{\varepsilon}{2}.
\end{equation}
For every $\varphi\in C(K)$, SDE stability gives
\[\left[(\theta,u)\longmapsto\mathbb E\!\left[
\varphi\!\left(\Theta_{t_{k+1}}^{t_k,\theta;u}\right)\right]\right]\in C(K\times U),\]
where the action $u$ is held fixed on $[t_k,t_{k+1})$. Compactness of $U$, Bellman backward induction and measurable selection therefore yield Borel state feedbacks $\alpha_0,\ldots,\alpha_{K_\delta-1}$ attaining the grid infimum.

We construct $w_k$ recursively for $k=K_\delta-1,\ldots,0$. Let $\mu_k$ be the law of $\Theta_{t_k}$ under the original minimizing policy. Having chosen $w_{k+1},\ldots,w_{K_\delta-1}$, let $G_k(\theta,u)$ be the expected terminal cost from $(t_k,\theta)$ when action $u$ is used on $[t_k,t_{k+1})$ and these feedbacks are used thereafter. 

There exist a sequence of Lipschitz function $w_{k,n}\in C(\mathbb R^{d_\theta};U)$ such that
\[\int_K|w_{k,n}(\theta)-\alpha_k(\theta)|^2\,\mu_k(d\theta)\longrightarrow0.\]
For every $\rho>0$,
\[\begin{aligned}
&\int_K\left|G_k(\theta,w_{k,n}(\theta))-G_k(\theta,\alpha_k(\theta))\right|\,\mu_k(d\theta)
\\&\quad\le\sup_{\substack{\theta\in K,\ u_1,u_2\in U\\ |u_1-u_2|\le\rho}}
|G_k(\theta,u_1)-G_k(\theta,u_2)|+\frac{2\|G_k\|_\infty}{\rho^2}
\int_K|w_{k,n}(\theta)-\alpha_k(\theta)|^2\,\mu_k(d\theta).
\end{aligned}\]
By uniform continuity of $G_k$, first choosing $\rho>0$ sufficiently small and then $n$ sufficiently large, we may select $w_k=w_{k,n}$ such that
\[\left|\int_K\bigl[G_k(\theta,w_k(\theta))-G_k(\theta,\alpha_k(\theta))\bigr]
\,\mu_k(d\theta)\right|\le \frac{\varepsilon}{2K_\delta}.\]
During the replacement at step $k$, all earlier feedbacks remain unchanged, so the state distribution at $t_k$ is still $\mu_k$. Summing the successive cost changes gives, for the resulting control
\[
u_r^\delta=w_k\!\left(\Theta_{t_k}^{t,\theta;u^\delta}\right),
\qquad r\in[t_k,t_{k+1}),
\]
the telescoping identity
\[\begin{aligned}
J(t,\theta;u^\delta)-\inf_{u\in\mathcal U_t(\pi)}J(t,\theta;u)&=
\sum_{k=0}^{K_\delta-1}\int_K
\bigl[G_k(\theta,w_k(\theta))-G_k(\theta,\alpha_k(\theta))\bigr]
\,\mu_k(d\theta)\le\frac{\varepsilon}{2}.
\end{aligned}\]
Combining this estimate with \eqref{eq:lipschitz-markov-uniform-grid-density}, we obtain
\[V^{\mathrm S,\eta}(t,\theta)\le V_S^{\mathrm{sd},\eta}(t,\theta)
\le J(t,\theta;u^\delta)\le V^{\mathrm S,\eta}(t,\theta)+\varepsilon.\]
\end{proof}

\subsection{Main convergence result}
We now combine the preceding results to establish convergence of the auxiliary discrete control problems. Tightness and the identification of weak limits yield the lower bound, while the value density of Lipschitz step-feedback controls and their approximation on moving auxiliary grids yield the matching upper bound. The following theorem gives the resulting convergence of the discrete values under the simultaneous limits $\delta_n\downarrow0$, $\eta_n\to\eta_*$, and $(t_n,\theta_n)\to(t,\theta)$.
\begin{theorem}
\label{thm:auxiliary-value-convergence}
Let $\delta_n\downarrow0$, $\eta_n\in[0,\bar\eta]$ with $\eta_n\to\eta_*$, and $(t_n,\theta_n)\to(t,\theta)$ in $[0,T]\times\mathbb R^{d_\theta}$. If $(T-t_n)/\delta_n\in\mathbb N_0$ for every $n$, then
\[
V^{\delta_n,\eta_n}(t_n,\theta_n)
\longrightarrow V^{\eta_*}(t,\theta).
\]
\end{theorem}

\begin{proof}
Write $V_n:=V^{\delta_n,\eta_n}(t_n,\theta_n)$. Along a subsequence realizing $\liminf_n V_n$, choose $\varepsilon_n$-optimal rules $\bar{\mathbb P}_n$, with $\varepsilon_n\downarrow0$. By Lemma~\ref{tightness} and Lemma~\ref{distocont}, a further subsequence converges weakly to some $\bar{\mathbb P}\in\mathcal P^{\mathrm{rel},\eta_*}(t,\theta)$.

Since terminal evaluation is $J_1$-continuous, continuity of $L$ and uniform integrability in \eqref{eq:discrete-terminal-ui} give convergence of the expected terminal costs along this subsequence. Hence
\[
\liminf_{n\to\infty}V_n
=\mathbb E^{\bar{\mathbb P}}[L(\Theta_T)]
\geq V^{\mathrm{rel},\eta_*}(t,\theta)
=V^{\eta_*}(t,\theta).
\]

For $\varepsilon>0$, choose by \eqref{sd-value} a rule $\bar{\mathbb P}^{\varepsilon}
\in\mathcal P_S^{\mathrm{sd},\eta_*}(t,\theta)$ with cost at most $V^{\eta_*}(t,\theta)+\varepsilon$. Lemma~\ref{lem:moving-sd-recovery} gives admissible discrete rules $\bar{\mathbb P}_n^\varepsilon$ whose expected terminal costs converge to that of $\bar{\mathbb P}^{\varepsilon}$. Therefore,
\[
\limsup_{n\to\infty}V_n
\leq \lim_{n\to\infty}
      \mathbb E^{\bar{\mathbb P}_n^\varepsilon}[L(\Theta_T)]
=\mathbb E^{\bar{\mathbb P}^{\varepsilon}}[L(\Theta_T)]
\leq V^{\eta_*}(t,\theta)+\varepsilon.
\]
Letting $\varepsilon\downarrow0$ proves the claim.
\end{proof}
On the diagonal $\delta=\eta$, the auxiliary recursion coincides with localized SGD. The following corollary identifies its limiting optimal value through the zero-noise dynamics.

\begin{corollary}[Diagonal limit for localized SGD]
\label{sgd-value-convergence}
Fix $R>0$ and $\theta\in\mathbb R^{d_\theta}$. For $t<T$ and every sequence $\eta_n\in(0,\bar\eta]$ decreasing to zero with $(T-t)/\eta_n\in\mathbb N$,
\[V^{\eta_n,\eta_n}(t,\theta)\longrightarrow V^0(t,\theta)=L\!\left(\Theta_T^{t,\theta;u_{\max}}\right),\]
where $\Theta^{t,\theta;u_{\max}}$ denotes the zero-noise state process under the constant control $u_s\equiv u_{\max}$. This control attains $V^0(t,\theta)$. In particular, $V^{\eta_n,\eta_n}(T,\theta)=V^0(T,\theta)=L(\theta).$
\end{corollary}
\begin{proof}
Taking $\delta_n=\eta_n$ and $\eta_*=0$ in Theorem~\ref{thm:auxiliary-value-convergence} gives
\[
V^{\eta_n,\eta_n}(t,\theta)\longrightarrow V^0(t,\theta).
\]
 By uniqueness for the localized ODE, every admissible strong control changes only the speed along the gradient-flow trajectory generated by $-\chi_R\nabla L$. The cumulative evolution time along this flow is $\int_t^T u_s\,ds$, whereas the constant control $u_{\max}$ gives $u_{\max}(T-t)$.
Along the trajectory under this constant control,
\[\frac{d}{ds}L\!\left(\Theta_s^{t,\theta;u_{\max}}\right)
=-u_{\max}\chi_R\!\left(\Theta_s^{t,\theta;u_{\max}}\right)
\left\|\nabla L\!\left(\Theta_s^{t,\theta;u_{\max}}\right)\right\|^2\le0.\]
Since $\int_t^T u_s\,ds\le u_{\max}(T-t),$ every admissible strong control satisfies
\[L\!\left(\Theta_T^{t,\theta;u}\right)\ge L\!\left(\Theta_T^{t,\theta;u_{\max}}\right)
.\]
Taking expectations and the infimum over strong controls and applying Proposition~\ref{value-equi} yields
\[V^0(t,\theta)=L\!\left(\Theta_T^{t,\theta;u_{\max}}\right).\]
\end{proof}

\begin{remark}
At positive noise levels, the learning-rate multiplier scales both the drift and the diffusion. Finite SGD steps and extensions with running control costs can further affect schedule selection. The corollary provides a zero-noise value benchmark for studying feedback convergence and the asymptotic optimality of adaptive schedules.
\end{remark}

\section{Experiments}
\subsection{Experimental Design and Workflow}
\paragraph{Setup and Paired Design}
We compare the HJB-induced optimizer with Adam at three fixed learning rates on three 100-dimensional equations: the linear quadratic Hamilton-Jacobi-Bellman (HJB-LQ) equation, the Allen-Cahn equation and the nonlinear Black-Scholes equation with default risk. For each equation, the formal cohort contains four optimization methods and ten matched random seeds, giving 40 runs per equation. All expected runs completed successfully and were included in the analysis; no seed was removed as an outlier or excluded after inspection of the results. All runs were executed on an NVIDIA GeForce RTX 4090 GPU.

All methods use a shared $Z$-network conditioned on normalized time. The input consists of normalized time and the 100-dimensional state $X_t$, and the network architecture is
\[
101\rightarrow110\rightarrow110\rightarrow100,
\]
with Softplus activations after the two hidden layers and no output activation. All computations use double precision. 

One complete independent-seed training run is the statistical unit. Within each equation-specific cohort, the same seed serves as the pairing key across the four methods. This aligns the model initialization and the random streams used for updates and validation. For each run, a fixed validation batch is sampled once from a validation-specific random stream and reused throughout training. The HJB controller uses separate pilot and curvature random streams. The comparison therefore concerns the complete optimization schemes rather than an isolated learning-rate schedule: the HJB-induced optimizer performs additional pilot and curvature computations, whereas the Adam baselines do not.

For a base seed $s$, model initialization uses the global random seed $s$. The two pilot streams use $s+101$ and $s+202$, respectively. The curvature, update and validation streams use $s+303, s+404$ and $s+505$ respectively. Thus, for the same seed, the update and validation streams are matched across methods. The additional controller estimates use their own independent streams.

The equation-specific settings are summarized as follows. For Allen-Cahn, the endpoint is 6000 updates, the HJB base learning rate is $0.008$, the Adam learning rates are $\{0.0005,0.0008,0.001\}$, the validation set contains 1024 paths, and $u_{\min}=0.05$. For HJB-LQ, the endpoint is 8000 updates, the HJB base learning rate is $0.01$, the Adam learning rates are $\{0.005,0.008,0.01\}$, the validation set contains 1024 paths, and $u_{\min}=0.05$. For Black-Scholes with default risk, the endpoint is 7000 updates, the HJB base learning rate is $0.008$, the Adam learning rates are $\{0.005,0.008,0.01\}$, the validation set contains 1024 paths, and $u_{\min}=0.005$. In all three equations, $u_{\max}=10$.

\paragraph{Local HJB surrogate and stochastic controller.}
In the theoretical control formulation, the optimal control depends on an unknown value function $V(t,\theta)$ and its derivatives with respect to the model parameters $\theta$. Directly solving the associated HJB equation over the high-dimensional DeepBSDE parameter space is computationally impractical. Motivated by \cite{GuoMounjid2024}, we use the current DeepBSDE loss $L(\theta)$ as a local surrogate for the value function when constructing the coefficients of the local Hamiltonian. This is a local approximation, not a global numerical solution of the parameter-space HJB equation.

The target quantities are $a(\theta)=\|\nabla L(\theta)\|_2^2$ and $n(\theta)=\frac{1}{M_{\rm u}}
\operatorname{tr}\!\left(\nabla^2L(\theta)\Sigma(\theta)\right)$ where $\Sigma(\theta)$ is the covariance of single-sample gradients and $M_{\rm u}$ is the update-batch size. The controller is refreshed every ten parameter updates and is held fixed between refreshes. At refresh step $k$, we compute two mean gradients, $G_k^{(1)}$ and $G_k^{(2)}$ on independent pilot batches. An independent curvature batch defines the empirical Hessian
\[
\widehat H_k=\nabla_\theta^2
\widehat L_{\mathcal B_k^{\rm c}}(\theta_k).
\]
The raw estimators are
\begin{align}
\widetilde a_k&=\left\langle G_k^{(1)},G_k^{(2)}\right\rangle,\\
\widetilde n_k&=\frac{M_{\rm p}}{2M_{\rm u}}\left\langle
G_k^{(1)}-G_k^{(2)},\widehat H_kG_k^{(1)}-\widehat H_kG_k^{(2)}\right\rangle.
\end{align}
The full Hessian is not formed explicitly; the Hessian--vector products are computed by automatic differentiation. Here $M_{\rm p}$, $M_{\rm c}$ and $M_{\rm u}$ denote the pilot-, curvature- and update-batch sizes, respectively; we set $M_{\rm p}=M_{\rm c}=M_{\rm u}=64$.

With refresh count $r$ and $\beta=0.9$, the bias-corrected exponential moving averages are
\begin{align}
m_r^a&=\beta m_{r-1}^a+(1-\beta)\widetilde a_k,
&\widehat a_k&=\frac{m_r^a}{1-\beta^r},\\
m_r^n&=\beta m_{r-1}^n+(1-\beta)\widetilde n_k,
&\widehat n_k&=\frac{m_r^n}{1-\beta^r}.
\end{align}
Before constructing the controller, we project these estimates onto safe nonnegative values:
\[a_k^+=\max\{\widehat a_k-\rho_a,0\},
\qquad n_k^+=\max\{\widehat n_k+\rho_n,0\}.\]
The reported experiments use $\rho_a=\rho_n=0$. The candidate and implemented control multipliers are
\[u_k^{\rm H}=\frac{\lambda a_k^+}{\alpha+\eta_0n_k^+},
\qquad u_k=\operatorname{clip}(u_k^{\rm H},u_{\min},u_{\max}),\]
where $\eta_0$ is the equation-specific HJB base learning rate, $\lambda=1$ and $\alpha=10^{-3}$. Since $n_k^+\geq0$, the denominator is bounded below by $\alpha$. During the first 20 updates, we set $u_k=1$. After this warm-up period, the parameter update is
\[\theta_{k+1}=\theta_k-\eta_0 u_kG_k^{\rm upd},\]
where $G_k^{\rm upd}$ is computed from an independent 64-path update batch sampled only after $u_k$ has been determined. Thus, $u_k$ depends only on information available before the parameter update.

\paragraph{Evaluation, timing and threshold protocol.}
Evaluation is performed every 100 parameter updates on the fixed validation batch. The primary endpoint metrics are the validation loss and $|\widehat Y_0-Y_0^{\rm ref}|$. Each metric is first computed per independent seed and then summarized by the arithmetic mean and sample standard deviation over all ten-seeds.

The reported computational cost is training-loop elapsed time, not end-to-end process wall time. The timer includes parameter updates, periodic validation, pilot-gradient calculations, Hessian-vector products, curvature estimation, controller refreshes, and other method-specific work executed inside the training loop.  

For seed $s$, define the error and run-specific threshold as
\[
e_s(k)=\left|\widehat Y_{0,s}^{(k)}-Y_0^{\rm ref}\right|,
\qquad
\tau_s=0.1e_s(0).
\]
The step to threshold is the first recorded checkpoint
\[
K_s=\min\left\{
k\in\{0,100,200,\ldots\}:e_s(k)\leq\tau_s
\right\}.
\]
Thus, $K_s$ is the first observed hit on the 100-update evaluation grid, not the exact unobserved crossing iteration or a sustained-convergence criterion. Time to threshold (TTT) is the training-loop elapsed time at $K_s$. Runs that do not reach a threshold are retained in the denominator and reported as not reached. All 120 runs reached the $Y_0$-error threshold.

\subsection{Hamilton-Jacobi-Bellman linear-quadratic equation}
We consider the 100-dimensional HJB-LQ benchmark with quadratic control cost from \cite{HanJentzenE2018}:
\begin{equation}
\partial_t v+\Delta v-\|\nabla v\|_2^2=0,
\qquad
v(T,x)=\log\!\left(\frac{1+\|x\|_2^2}{2}\right).
\label{eq:hjb-lq}
\end{equation}
The Cole--Hopf transformation gives
\[
v(t,x)=-\log\mathbb E\!\left[
\frac{2}{1+\|x+\sqrt{2}W_{T-t}\|_2^2}
\right].
\]
At $x_0=0$, we use $Y_0^{\rm ref}=4.590161724604883$. The forward process is $dX_t=\sqrt{2}\,dW_t$, and the BSDE driver is $f(z)=-\frac12\|z\|_2^2$. We set $T=1$, use $N=20$ time steps and write $g_{\rm HJB}(x)=\log((1+\|x\|_2^2)/2)$. We initialize the trainable scalar \(Y_0\) to \(0.5\) in all runs. The empirical terminal mismatch is
\[
\mathcal L(\theta,Y_0)=\frac{1}{B}\sum_{b=1}^B
\left|Y_N^{(b)}-g_{\rm HJB}(X_N^{(b)})\right|^2,
\qquad B=64.
\]

\begin{table*}[t]
\centering
\small
\caption{Results on HJB--LQ at update 8000. Values are mean $\pm$ sample standard
deviation over ten matched seeds. Elapsed quantities use the training-loop timer and
include validation and method-specific controller work.}
\label{tab:hjb-lq-results}
\resizebox{\textwidth}{!}{%
\begin{tabular}{lccccc}
\toprule
Method & Validation loss & $|Y_0-Y_0^{\rm ref}|$ & Endpoint elapsed (s)
& $Y_0$-TTT (s) & Reached \\
\midrule
HJB-induced & $0.020329\pm0.000547$ & $0.009641\pm0.001074$
& $359.8\pm4.7$ & $8.45\pm6.56$ & 10/10 \\
Adam ($\eta=0.005$) & $0.024350\pm0.000688$ & $0.006503\pm0.003510$
& $298.8\pm10.1$ & $63.26\pm3.19$ & 10/10 \\
Adam ($\eta=0.008$)& $0.027364 \pm 0.001653$& $0.006601 \pm 0.004915$& $306.5 \pm 2.5	$& $62.26 \pm 4.44$& 10/10 \\
Adam ($\eta=0.01$)& $0.029623 \pm 0.001700$& $0.012448 \pm 0.005603$& $152.1 \pm 13.0$& $35.95 \pm 3.67$& 10/10 \\
\bottomrule
\end{tabular}%
}
\end{table*}

\begin{figure*}[t]
\centering
\includegraphics[width=\textwidth]{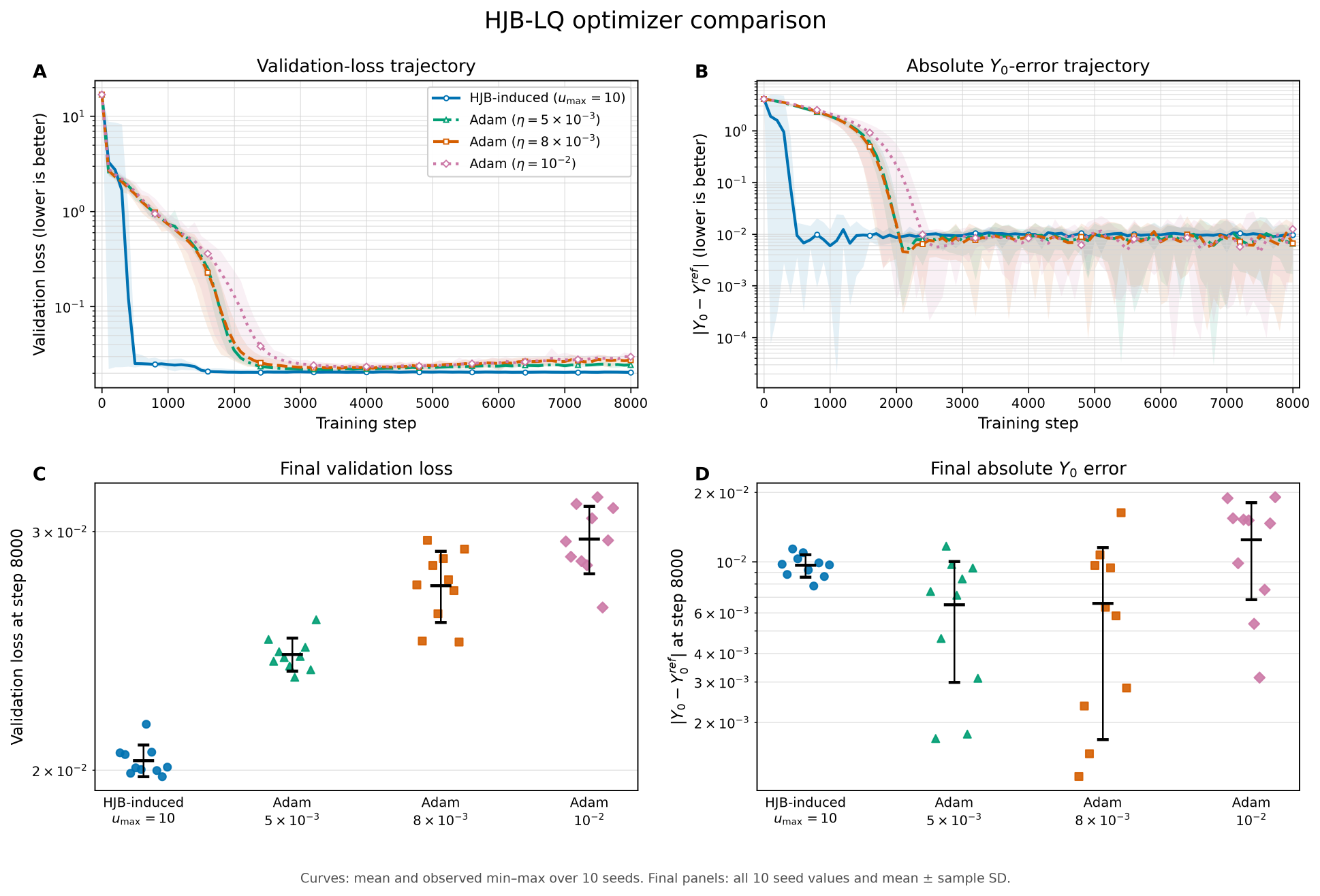}
\caption{Optimizer trajectories on HJB-LQ. Bold lines show the arithmetic mean over the ten matched seeds at each evaluation checkpoint, while faint lines show the individual seed trajectories. }
\label{fig:hjb-lq-trajectories}
\end{figure*}

At update 8000, HJB-induced achieves a mean validation loss of $0.020329\pm0.000547$, lower than the means of all three tested Adam settings. When runs are paired by seed identifier, its recorded endpoint validation loss is lower in all ten comparisons against each Adam setting. Its mean absolute $Y_0$ error, $0.009641\pm0.001074$, is higher than those of Adam at $\eta=0.005$ and $\eta=0.008$, but lower than that of Adam at $\eta=0.01$ ($0.012448\pm0.005603$). The corresponding numbers of seed-wise comparisons with a lower absolute error are 3/10, 2/10, and 6/10, respectively. All methods reach the run-specific threshold of 10\% of the initial absolute $Y_0$ error. On the 100-update evaluation grid, HJB-induced records a mean time to first hit of $8.45\pm6.56$ s, compared with $63.26\pm3.19$, $62.26\pm4.44$, and $35.95\pm3.67$ s for the three Adam settings, respectively. Its complete 8000-update training-loop time is higher: $359.8\pm4.7$ s, versus $298.8\pm10.1$, $306.5\pm2.5$, and $152.1\pm13.0$ s. Thus, the recorded results show lower validation loss and earlier threshold attainment for HJB-induced, with no uniform advantage in endpoint $Y_0$ accuracy. The first-hit results do not establish sustained convergence, and the elapsed-time differences do not isolate optimizer efficiency under identical hardware and validation conditions.

\subsection{Black-Scholes equation with default risk}
The second benchmark is a 100-dimensional nonlinear Black--Scholes equation with counterparty default risk \cite{HanJentzenE2018}. Let $v(t,x)$ denote the value of a European contingent claim, where $x=(x_1,\ldots,x_{100})$ contains the underlying asset prices. The value function satisfies
\begin{equation}
\frac{\partial v}{\partial t}
+\bar\mu x^\top\nabla_xv
+\frac{\bar\sigma^2}{2}\sum_{i=1}^{100}x_i^2
\frac{\partial^2v}{\partial x_i^2}-\left[(1-\delta)Q(v)+r\right]v=0,
\end{equation}
with terminal condition $v(T,x)=g(x)=\min\{x_1,\ldots,x_{100}\}$. We use
\[
T=1,\quad \bar\mu=0.02,\quad \bar\sigma=0.2,
\quad r=0.02,\quad \delta=\frac23,
\]
and initialize $X_0=(100,\ldots,100)$. The value-dependent default intensity is
\begin{equation}
Q(y)=
\begin{cases}
0.20, & y\leq50,\\
0.20-0.009(y-50), & 50<y<70,\\
0.02, & y\geq70.
\end{cases}
\label{eq:default-intensity}
\end{equation}
The BSDE driver is
\[
f(y)=-[(1-\delta)Q(y)+r]y.
\]
Although $Q$ is continuous and piecewise affine, the resulting driver $f$ is continuous and globally Lipschitz but not $C^1$ at $y=50$ and $y=70$, where its derivative has jump discontinuities. We deliberately retain this unsmoothed driver. Consequently, this benchmark lies outside the smooth-driver regime used in our differentiability analysis and serves as an empirical stress test of the implemented controller beyond that regime. Performance on this problem should therefore be interpreted as evidence of empirical robustness to switching nonlinearities.

We use $N=40$ uniform time steps. The forward process is discretized as
\begin{align*}
X_{n+1,i}=(1+\bar\mu\Delta t)X_{n,i}
+\bar\sigma X_{n,i}\Delta W_{n,i},
\Delta W_n\sim\mathcal N(0,\Delta t I_{100}).
\end{align*}
The network input consists of $t_n/T$ and the normalized state $(X_n-100)/100$. The state normalization changes only the network parameterization, not the stochastic equation. We initialize the trainable scalar \(Y_0\) to \(45\) in all runs. and minimize
\[
\mathcal L(\theta,Y_0)=\frac{1}{B}\sum_{b=1}^B
\left|Y_N^{(b)}-g(X_N^{(b)})\right|^2,
\qquad B=64.
\]
For evaluation, we use $Y_0^{\rm ref}=57.3$.

\begin{table*}[t]
\centering
\small
\caption{Results on the Black-Scholes equation with default risk at update 7000.
Values are mean $\pm$ sample standard deviation over ten matched seeds. Elapsed
quantities use the training-loop timer and include validation and method-specific
controller work.}
\label{tab:bs-default-risk-results}
\resizebox{\textwidth}{!}{%
\begin{tabular}{lccccc}
\toprule
Method & Validation loss & $|Y_0-Y_0^{\rm ref}|$ & Endpoint elapsed (s)
& $Y_0$-TTT (s) & Reached \\
\midrule
HJB-induced & $25.087\pm0.908$ & $0.1785\pm0.0825$
& $481.7\pm9.2$ & $41.29\pm3.17$ & 10/10 \\
Adam ($\eta=0.005$) & $24.757\pm1.189$ & $0.2555\pm0.0464$
& $355.5\pm3.3$ & $187.69\pm1.84$ & 10/10 \\
Adam ($\eta=0.008$) & $24.855\pm1.105$ & $0.2639\pm0.0652$
& $354.2\pm1.9$ & $126.41\pm0.69$ & 10/10 \\
Adam ($\eta=0.01$) & $24.951\pm1.081$ & $0.2666\pm0.0763$
& $356.7\pm4.6$ & $102.05\pm1.17$ & 10/10 \\
\bottomrule
\end{tabular}%
}
\end{table*}

\begin{figure*}[t]
\centering
\includegraphics[width=\textwidth]{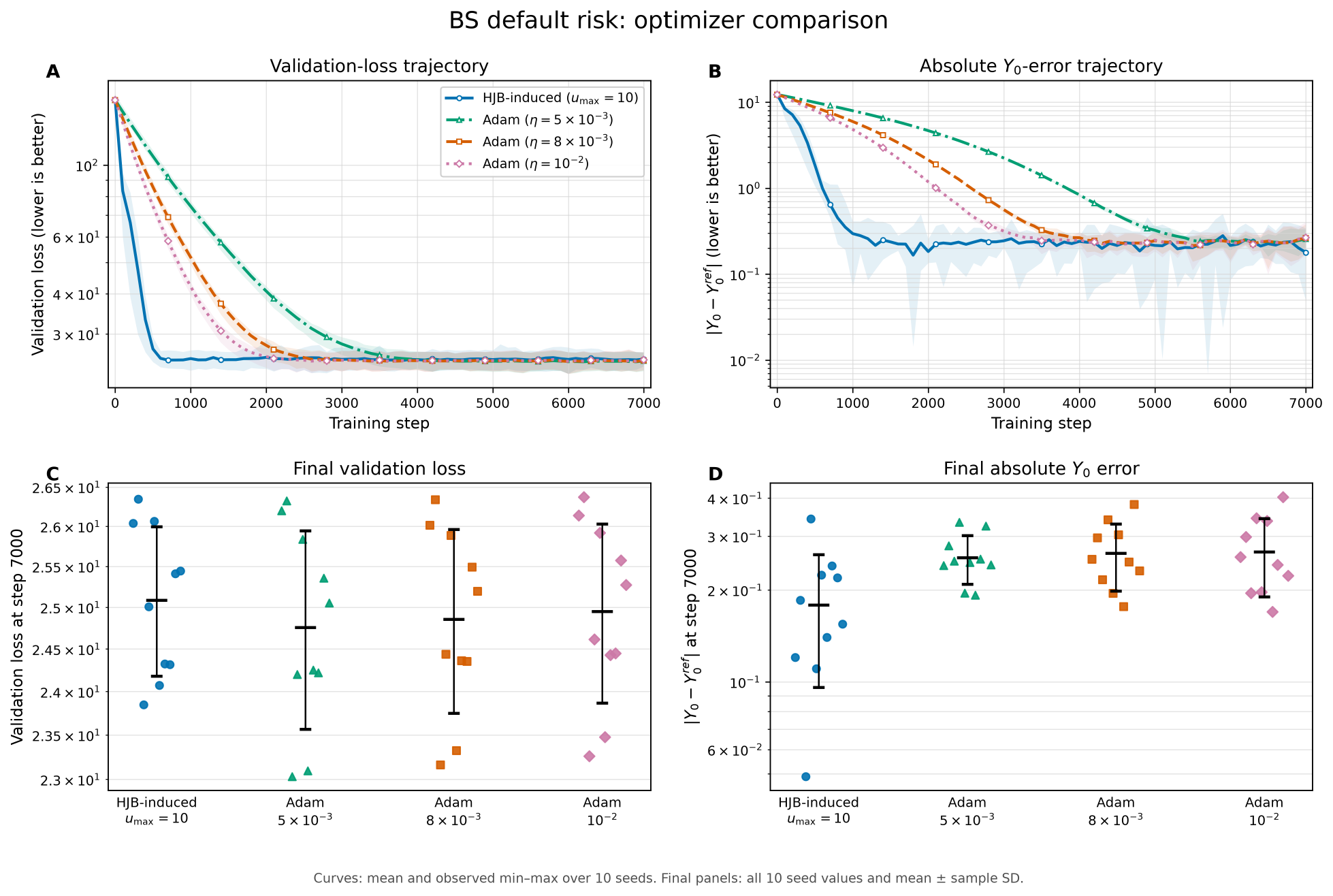}
\caption{Optimizer trajectories on the Black-Scholes equation with default risk. Faint
lines show the ten individual seed runs, and bold lines show their arithmetic means.
Both vertical axes are logarithmic. The formal endpoint is update 7000.}
\label{fig:bs-default-risk-trajectories}
\end{figure*}
At update 7000, HJB-induced controller achieves a mean absolute $Y_0$ error of $0.1785\pm0.0825$, compared with $0.2555\pm0.0464$, $0.2639\pm0.0652$ and $0.2666\pm0.0763$ for Adam. HJB-induced controller has the lower absolute error in 9/10, 9/10, and 10/10 matched seeds, respectively. Its mean validation loss is $25.087\pm0.908$, whereas the Adam means are $24.757$-$24.951$; relative to Adam at $\eta=0.005$, Adam has the lower validation loss in 9/10 matched seeds, while HJB-induced controller has the lower $Y_0$ error in 9/10. HJB-induced controller records an earlier first $Y_0$-threshold hit ($41.29\pm3.17$ s) than the Adam settings ($102.05$-$187.69$s), but its complete 7000-update time is higher ($481.7\pm9.2$ s versus approximately $354$-$357$ s). HJB-induced achieved a lower mean absolute error relative to \(Y_0^{\rm ref}=57.3\) at update 7000 and a shorter mean time to the first threshold hit than each Adam setting. Its mean endpoint validation loss and mean training-loop time over 7000 updates were higher than those of all three Adam settings.

\subsection{Allen-Cahn equation}
We consider the 100-dimensional Allen-Cahn benchmark \cite{HanJentzenE2018} in terminal-value form with $T=0.3$,
\begin{equation}
\begin{gathered}
\partial_t v+\Delta v+v-v^3=0,\\
v(T,x)=g(x)=\frac{1}{2+0.4\|x\|_2^2}.
\end{gathered}
\label{eq:allen-cahn}
\end{equation}
The corresponding BSDE is
\begin{align}
dX_t&=\sqrt{2}\,dW_t,\qquad X_0=0,\\
dY_t&=-(Y_t-Y_t^3)\,dt+Z_t^\top dW_t,\qquad Y_T=g(X_T).
\end{align}
We divide $[0,T]$ into $N=100$ uniform steps of size $\Delta t=T/N$ and use $X_{n+1}=X_n+\sqrt{2}\,\Delta W_n$ with $\Delta W_n\sim\mathcal N(0,\Delta t I_{100})$. The shared network evaluates $Z_n=\mathcal Z_\theta(t_n/T,X_n)$. We initialize the trainable value at $Y_0=0.05$ and minimize the mean squared terminal residual on each training batch of size $B=64$,
\[
\mathcal L_{\mathcal B}(\theta,Y_0)
=\frac{1}{B}\sum_{b=1}^B\bigl|Y_N^{(b)}-g(X_N^{(b)})\bigr|^2.
\]
Validation loss is the same mean squared residual evaluated on a fixed batch of 1024 paths, shared by the four methods within each matched seed and reused throughout training.

From the rigorous enclosure $0.05278003<v(0,0)<0.05278186$ we take the midpoint $Y_0^{\rm ref}=0.052780945$ as the reference value, giving the deterministic error bound $|Y_0^{\rm ref}-v(0,0)|<9.15\times10^{-7}$. We use $Y_0^{\rm ref}$ only to evaluate the initial-value predictions.

For seed $s$ and recorded update $k$, we compute $e_s(k)=|\widehat Y_{0,s}^{(k)}-Y_0^{\rm ref}|$. The run-specific target is $\tau_s=0.1e_s(0)$. The time to threshold ($Y_0$-TTT) is the recorded training-loop time at the first $k\in\{0,100,\ldots,6000\}$ with $e_s(k)\le\tau_s$.

\begin{table*}[t]
\centering
\small
\caption{Allen-Cahn results at update 6000. Continuous metrics are reported
as mean $\pm$ sample standard deviation over ten matched seeds. The initial-value errors and
$Y_0$-TTT use $Y_0^{\rm ref}=0.052780945$. Times include validation and
method-specific controller work.}
\label{tab:allen-cahn-results}
\resizebox{\textwidth}{!}{%
\begin{tabular}{lccccc}
\toprule
Method & Validation loss & $|\widehat Y_0-Y_0^{\rm ref}|$ & Endpoint elapsed (s)
& $Y_0$-TTT (s) & Reached \\
\midrule
HJB-induced & $(2.5300\pm0.1254)\times10^{-5}$
& $(1.0778\pm0.2561)\times10^{-4}$
& $684.9\pm12.1$ & $480.8\pm46.3$ & 10/10 \\
Adam ($\eta=0.0005$) & $(2.6719\pm0.2101)\times10^{-5}$
& $(2.2299\pm1.4479)\times10^{-4}$
& $398.4\pm7.0$ & $8.18\pm2.81$ & 10/10 \\
Adam ($\eta=0.0008$) & $(3.2384\pm0.2593)\times10^{-5}$
& $(4.8362\pm2.7860)\times10^{-4}$
& $396.1\pm6.0$ & $9.46\pm3.47$ & 10/10 \\
Adam ($\eta=0.001$) & $(3.7063\pm0.2412)\times10^{-5}$
& $(5.3137\pm3.2577)\times10^{-4}$
& $393.6\pm2.3$ & $9.39\pm3.43$ & 10/10 \\
\bottomrule
\end{tabular}%
}
\end{table*}

\begin{figure*}[t]
\centering
\includegraphics[width=\textwidth]{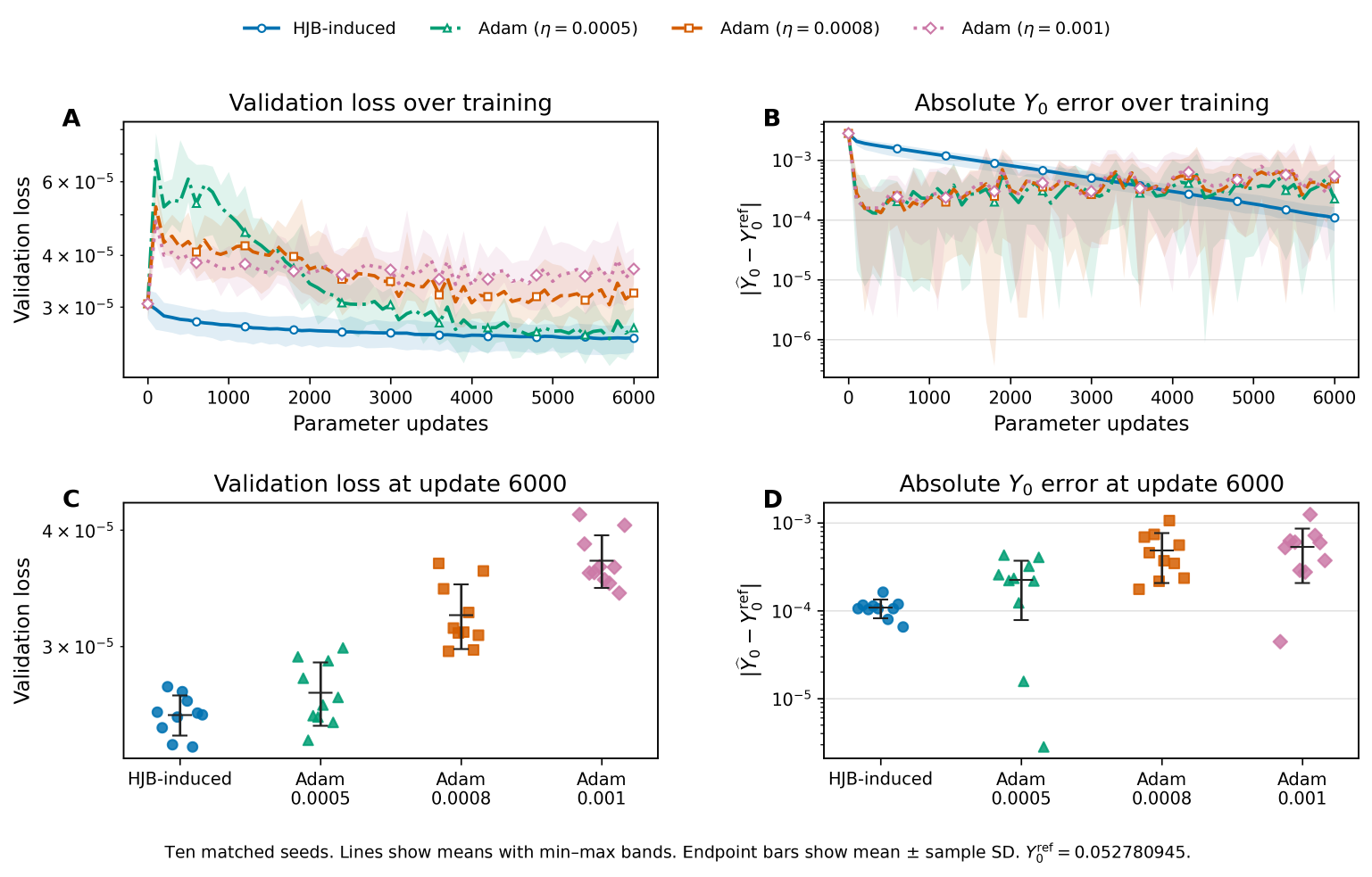}
\caption{Allen-Cahn validation loss and absolute initial-value error over
ten matched seeds. Panels A and B show arithmetic means with shaded ranges
from the minimum to the maximum across seeds at each recorded update.
Panels C and D show the update-6000 seed values as points, with bars showing
the mean $\pm$ one sample standard deviation. All four panels use
logarithmic vertical axes. Initial-value errors use
$Y_0^{\rm ref}=0.052780945$.}
\label{fig:allen-cahn-trajectories}
\end{figure*}

At update 6000, HJB-induced has the lowest mean absolute initial-value error and the lowest mean validation loss (Table~\ref{tab:allen-cahn-results}). For Adam learning rates $0.0005$, $0.0008$, and $0.001$, the paired counts favoring HJB-induced are 8/10, 10/10, and 9/10 for initial-value error and 7/10, 10/10, and 10/10 for validation loss. The smallest mean error gap between HJB-induced and Adam is $1.1521\times10^{-4}$. 

Across seeds, the sample standard deviation of the endpoint $\widehat Y_0$ is $2.5612\times10^{-5}$ for HJB-induced and $2.7086\times10^{-4}$, $5.3600\times10^{-4}$, and $6.3245\times10^{-4}$ for the three Adam settings. All ten HJB-induced estimates lie below the enclosure, while each Adam setting has four estimates below it and six above it. The absolute-error coefficients of variation are $0.24$, $0.65$, $0.58$ and $0.61$, respectively. The lower coefficient of variation for HJB-induced indicates that its endpoint absolute errors are less dispersed relative to their mean across the ten matched seeds. These statistics describe the ten matched seeds at the selected endpoint.

\FloatBarrier

\end{document}